\documentclass[11pt]{article}
\usepackage{mathrsfs}
\usepackage{mathtools}
\usepackage{amsfonts} 
\usepackage{bm}
\usepackage{multirow} 
\usepackage[title]{appendix} 
\usepackage{xcolor} 
\usepackage{textcomp}  
\usepackage{manyfoot}  
\usepackage{booktabs} 
\usepackage{algorithm}  
\usepackage{algorithmicx} 
\usepackage{algpseudocode} 
\usepackage{listings} 
\usepackage{wasysym,extarrows} 
\usepackage[all,pdf]{xy} 
\usepackage{graphicx}
\usepackage{epstopdf} 
\usepackage{caption}
\usepackage[normalem]{ulem} 
\allowdisplaybreaks[1] 
\usepackage[title]{appendix} 
\usepackage[square,numbers,sort&compress]{natbib}
\RequirePackage[colorlinks,naturalnames=false,hypertexnames=false,breaklinks]{hyperref}

\usepackage{color}

\newtheorem{theorem}{Theorem}[section]

\newtheorem{lemma}{Lemma}[section]

\newtheorem{definition}{Definition}[section]

\newtheorem{remark}{Remark}[section]

\newtheorem{assumption}{Assumption}

\numberwithin{equation}{section}
\numberwithin{algorithm}{section}

\newcommand{\cB}{\mathcal{B}}
\newcommand{\cC}{\mathcal{C}}
\newcommand{\cE}{\mathcal{E}}
\newcommand{\cF}{\mathcal{F}}
\newcommand{\cH}{\mathcal{H}}

\newcommand{\cL}{\mathcal{L}}

\newcommand{\cP}{\mathcal{P}}
\newcommand{\cR}{\mathcal{R}}

\newcommand{\R}{\mathbb{R}}
\newcommand{\Exp}{\mathbb{E}}
\newcommand{\bP}{\mathbb{P}}
\newcommand{\bQ}{\mathbb{Q}}

\newcommand{\bz}{\mathbf{z}}

\DeclareMathOperator*{\argmin}{arg\,min}

\title{Model and Algorithm for a Class of Stochastic Function Learning from Distribution-Driven Data
\footnote{Supported by National Key R\&D Program of China under project number 2022YFA1004000 and National Natural Science Foundation of China (No. 12371298).}
}

\author{Mengyao Zhang\footnote{School of Mathematical Sciences, Dalian University of Technology, Dalian 116024, China. {\sl  Email}: myz@mail.dlut.edu.cn.}
\quad Jia Wu\footnote{School of Mathematical Sciences, Dalian University of Technology, Dalian 116024, China. {\sl  Email}: wujia@dlut.edu.cn }\quad and \quad Liwei Zhang \footnote{National Frontiers Science Center for Industrial Intelligence and Systems Optimization, Northeastern University, Shenyang 110819, China; Key Laboratory of Data Analytics and Optimization for Smart Industry  (Northeastern University),  Ministry of Education, Shenyang 110819, China. {\sl Email}: Zhanglw@ mail.neu.edu.cn.}}

\date{}
\begin{document}
\maketitle
\begin{abstract}
Stochastic function learning has gained increasing attention in reinforcement learning and related applications. In this paper, we study a distribution-driven stochastic vector-valued function learning empirical risk minimization (ERM) problem and establish uniform deviation  generalization bounds between the empirical risk and generalization risk based on covering numbers. Moreover, we reformulate the ERM problem as a stochastic compositional minimax optimization under nonsmooth loss, and propose a novel mini-batch stochastic projected compositional gradient descent ascent (MSPCG) algorithm with mini-batch stochastic estimators and a modified moving-averaging momentum scheme. Under mild assumptions, MSPCG converges almost surely for the nonsmooth stochastic compositional minimax problem and achieves an expected convergence rates of $\mathcal{O}(k^{-1/3})$ in convex-concave case. Numerical experiments demonstrate that the proposed MSPCG method achieves improved convergence and enhanced stability for nonsmooth settings. 

\vskip 6 true pt \noindent \textbf{Key words}: 
Stochastic vector-valued function learning, Nonsmooth stochastic compositional minimax optimization, Expected convergence rates.
\vskip 12 true pt \noindent \textbf{AMS subject classification:} 90C47, 90C30, 62L20 
\end{abstract}
\bigskip\noindent

\section{Introduction}\label{sec:intro}

In this paper, we consider the following stochastic vector-valued function learning problem 
\begin{equation}\label{eq:minsup}
\displaystyle\min_{{F} \in {\cH}} \sup_{x \in X} \Exp_{\theta \sim \bQ}\left[\ell \left(\Exp_{\xi \sim \bP_{\theta}}[{F}(x;\xi)]-\Exp_{\xi \sim\bP_{\theta}}[{F}^\circ(x;\xi)]\right)\right],
\end{equation}
which aims to learn an optimal stochastic function that approximates an unknown target stochastic vector-valued function as closely as possible in expectation. $\cH\subset\{{F}:X\times\Xi\rightarrow \R^q\}$ is a compact hypothesis set consisting of stochastic functions with $X\subset\R^n$ being a bounded closed convex set, and $\Xi\subset\R^d$ being a compact support set of the probability distributions family of a random variable $\xi:\Omega\rightarrow\Xi$. We assume that the distribution of $\xi$ belongs to a parameterized family of distributions $\cP_{\bQ}:=\{\bP_{\theta}\in\cP(\Xi):\theta\;\text{is a realization of}\; \bm{\theta}\sim \bQ\}$, where $\cP(\Xi)$ denotes the collection of probability distributions supported on $\Xi$, and $\bQ$ is the probability distribution of the random vector $\bm{\theta}$ supported by $\Theta\subset\R^s$. $\ell:\mathbb{R}^q \to \mathbb{R}$ is a loss function. Such a formulation improves robustness against both approximation errors and  adversarial perturbations. 
Let $f^\circ:\R^n\times\Theta\rightarrow\R^q$ be expected value, i.e., $f^\circ(x,\theta):=\Exp_{\xi \sim \bP_{\theta}}[{F}^\circ(x;\xi)]$. 
Similarly, we have the notation $f(x,\theta):=\Exp_{\xi \sim \bP_{\theta}}[F(x;\xi)]$.

Earlier work has established the foundations of asymptotic convergence in stochastic optimization \citep{shapiro1989asymptotic,king1993asymptotic,shapiro2021lectures}. 
Subsequently, \cite{nemirovski2009robust} proposed mirror descent stochastic approximation  for solving general nonsmooth convex stochastic optimization and achieved an optimal iteration complexity of $\mathcal{O}(1/\epsilon^2)$. 
More recently, most first-order methods as stochastic gradient descent (SGD) and its variants have been developed, which can be traced back to the systematic work \citep{lan2020first}. For smooth stochastic optimization problems,  \cite{lan2012optimal,lan2020first} proposed stochastic accelerated gradient descent (SAGD) and obtained the optimal sample complexity. 
Extensive research has been conducted on stochastic function learning from distribution-driven data, such as decision making \citep{baardman2023role}, multistage optimization \citep{fairbrother2022problem} and reinforcement learning \citep{hua2019gan}.

In addition to classical stochastic optimization methods, recent studies have explored data-driven approaches that learn functional decision rules. Although these works differ from the stochastic function learning problem considered in this paper, they provide useful insights into both the methodology and algorithm. In particular, \cite{ban2019big} employed linear decision rules (LDR) to solve the newsvendor problem obtaining nonasymptotic optimal results, and they only focused on constructing decision rules. \cite{bertsimas2022data} proposed two approximation for both the  objective function and the optimizer via reproducing kernel Hilbert space (RKHS) regression to address data-driven optimization problems with parametric uncertainty, achieving asymptotic optimality. Subsequently, \cite{zhang2023data} introduced an empirical risk minimization (ERM) incorporating nonconvex piecewise affine decision rules (PADR) to learn a direct mapping from features to optimal decisions. While these approaches involve forms of functional approximation, their primary emphasis remains on the design and optimization of decision rules rather than on the theoretical study of learning stochastic functions and their generalization properties.

Stochastic minimax optimization problems \citep{vzavckova1966minimax} and related research have been proposed in recent years  \citep{shapiro2002minimax,bertsimas2010models,lin2020gradient,luo2020stochastic,essid2023implicit,wang2017stochastic,boct2023alternating,hamedani2021primal,zhou2024near}. 
For example, \cite{wang2017stochastic} introduced a two-timescale stochastic composite gradient descent method (SCGD) with the convergence rate of $\mathcal{O}(k^{-1/4})$ for nonsmooth (strongly) convex optimization problems and accelerated SCGD for solving smooth (strongly) convex optimization problems obtaining the convergence rate of $\mathcal{O}(k^{-2/7})$.  \cite{chen2021solving} presented a corrected stochastic compositional gradient (SCSC) method in a single-timescale  with a fixed batch size for solving smooth nonconvex compositional problem and the convergence rate matched SGD for non-compositional stochastic optimization. \cite{boct2023alternating} developed a proximal gradient descent algorithm for a special (stochastic) nonconvex-(strongly) concave minimax problem and demonstrated a new global convergence rate for finding a critical point.

It is worth noting that \cite{wu2024stochastic} has provided preliminary explorations and fundamental methodological research on learning stochastic functions, which leaves room for future work. Nevertheless, their study fails to consider vector-valued stochastic function under nonsmooth loss. In statistical learning, the key of  generalization analysis is to bound the generalization error of a learned function. While they characterized the gap between the empirical risk and the population risk using VC entropy theory, the corresponding generalization bounds can be further tightened. Moreover, the convergence rate of the proposed SCGDA algorithm remains to be enhanced. Motivated by the above discussion, this paper develops a comprehensive framework that advances the problem formulation, theoretical analysis, and algorithmic design. 

\subsection{Contributions}\label{subsec:contribu}
The main contributions of this work are summarized as follows.
\begin{itemize}
\item We consider the stochastic vector-valued function learning problem with a nested composite under the nonsmooth loss. To the best of our knowledge, it is the first unified method for solving this problem that employs  subdifferential calculus analysis and only imposes mild assumptions on the loss function, such as Lipschitz continuity and convexity.
\item We establish tighter uniform deviation high-probability generalization bounds between the empirical and generalization risk in the case of the nonsmooth loss by using covering numbers from statistical learning theory, without relying on specific distributional assumptions. 
\item We propose a mini-batch stochastic projected compositional gradient descent ascent (MSPCG) algorithm which incorporates mini-batch stochastic estimators to reduce variance and introduces a modified moving-averaging momentum scheme for inner-function estimation ensuring unbiasedness in nonsmooth composite settings. In addition, we show that MSPCG converges almost surely and achieves a faster expected convergence rate of $\mathcal{O}(k^{-1/3})$. 
Numerical experiments demonstrate the computational efficiency of MSPCG.
\end{itemize}	

\subsection{Structure of the paper}\label{subsec:stru}
The rest of this paper is organized as follows. In Section \ref{sec:model}, we reformulate the stochastic function learning problem \eqref{eq:minsup} as an ERM problem and present generalization bounds under mild assumptions. In Section \ref{sec:algoMSPCG}, we propose a MSPCG algorithm for solving the equivalent and tractable nonsmooth stochastic compositional minimax optimization. We further derive the auxiliary results of MSPCG and develop almost sure convergence and expected convergence rate in Section \ref{sec:proper}, \ref{sec:converge}. We conduct preliminary numerical experiments in Section \ref{sec:experiment} and conclude this paper in Section \ref{sec:conclu}.

\subsection{Notation}\label{subsec:notation}
Let $\R^n$ denote the $n$-dimensional Euclidean space endowed with the inner product $\langle x,y\rangle=\sum_{i=1}^n{x_iy_i}$ and the induced norm $\|x\|$. The $\ell_\infty$ norm of the vector $x\in\R^n$ is $\|x\|_\infty=\max\{|x_i|: 1\leq i\leq n\}$. For ${F}(x;\xi):=[F^{(1)}(x;\xi),\dots,F^{(q)}(x;\xi)]^\top\in\R^q$, denote $\nabla{F}(x;\xi)$ the Jacobian of ${F}(\cdot;\xi)$ at $x$, i.e., $\nabla{F}(x;\xi)=[\nabla F^{(1)}(x;\xi),\dots,\nabla F^{(q)}(x;\xi)]^\top\in\R^{q\times n}$, where $\nabla F^{(i)}(x;\xi)\in\R^{n}$.  $[q]:=\{1,2,\dots,q\}$, where $q$ is a positive integer. For brevity, we use the abbreviation
\emph{w.r.t} for with respect to, \emph{a.s} for almost surely and \emph{w.p.1} for with probability 1. We denote $\Pi_C$ as the metric projection of $x\in \R^n$   onto a closed convex set $C\subseteq \R^n$, i.e., $\Pi_C(x)=\argmin\left\{\|y-x\|: y\in C\right\}$. $\mathcal{N}_\mathcal{X}(x)$ is the normal cone of the convex set $\mathcal{X}$ at a point $x \in \mathcal{X}$. 	For a convex function $f:\R^n\rightarrow\R\cup\{+\infty\}$, the subdifferential of $f$ at $x\in\mathrm{dom}\,(f)$ is defined as $\partial f(x):=\left\{v\in\R^n: f(y)\geq f(x)+\langle v,y-x\rangle,\; \forall y\in\R^n\right\}$, and the Clarke subdifferential $\partial_C f(x) = \partial f(x)$. 

\section{Model Reformulation and Generalization Bounds}\label{sec:model}

In this section, we reformulate the stochastic vector-valued function learning problem \eqref{eq:minsup} as an ERM problem and establish generalization bounds of the ERM method to learn the stochastic function by using covering number. Note that it reveals the dependence on the complexity of the hypothesis space $\cH$ and sample numbers. We first define the generalized risk of $F\in\cH$ for the nonsmooth loss as
\begin{equation}\label{eq:ef}
\cE(F):=\displaystyle \sup_{x \in X} \Exp_{\theta \sim \bQ}[\ell(\Exp_{\xi \sim \bP_{\theta}}[F(x;\xi)]-\Exp_{\xi \sim \bP_{\theta}}[F^\circ(x;\xi)])],
\end{equation} 
the problem (\ref{eq:minsup}) can be written as the following generalized risk minimization
\begin{equation}\label{eq:minH}
\displaystyle\min_{F\in {\cH}}\cE(F) :=  \sup_{x \in X} \Exp_{\theta \sim \bQ}[\ell(\Exp_{\xi \sim \bP_{\theta}}[F(x;\xi)]-\Exp_{\xi \sim \bP_{\theta}}[F^\circ(x;\xi)])].
\end{equation}

The goal of our work is to seek an optimal $F^* \in \mathcal{H}$ that approximates the target stochastic function $F^\circ$. Since $F^\circ$ is unobservable and its expectation is intractable, empirical risk minimization (ERM) method is commonly used to approximate  the expected objective based on observable historical data in statistical learning  theory.  
Before proceeding, we turn to construct a distribution data set $\bz=\{(x_j,\theta_t,\Exp_{\xi \sim \bP_{\theta_t}}[{F}^\circ(x_j;\xi)]): j \in [p], \, t \in [m]\}$. Here, $X' =\{x_1, \dots, x_p\} \subset X$ is a set of trial points, $\{\theta_t\}_{t=1}^m$ are independent and identically distributed (i.i.d.) samples drawn from a distribution $\bQ$. For each $\theta_t$, the conditional distribution $\bP_{\theta_t} \in \{\bP_{\theta_1},\cdots,\bP_{\theta_m}\} \subset \cP_\bQ$  is parameterized by $\theta_t$. Thus, the expected value $	f^\circ(x_j,\theta_t):=\Exp_{\xi \sim \bP_{\theta_t}}[{F}^\circ(x_j;\xi)]$ is tractable. In this framework, we can define the empirical risk for the data set $X'$ as
\begin{equation}\label{meq:ezf}
\displaystyle \cE_{{\bz}}(F):=\max_{x\in X'}\frac{1}{m} \sum_{t=1}^m \ell(\Exp_{\xi \sim \bP_{\theta_t}}[F(x;\xi)]-\Exp_{\xi \sim \bP_{\theta_t}}[F^\circ(x;\xi)]).
\end{equation}
Consequently, the ERM problem is defined by 
\begin{equation}\label{eq:ermf}
\displaystyle \min_{F\in{\cal H}}{\cE}_{{\bz}}(F)=\min_{F\in {\cal H}}\max_{x\in X'} \frac{1}{m} \sum_{t=1}^m \ell(\Exp_{\xi \sim \bP_{\theta_t}}[F(x;\xi)]-\Exp_{\xi \sim \bP_{\theta_t}}[F^\circ(x;\xi)]),
\end{equation}
which is also expressed as a stochastic compositional minimax problem. Below we present the definition of covering numbers and other assumptions to establish generalization bounds, and show that covering numbers can characterize the complexity of the hypothesis class $\cH$.

\begin{definition}\label{de:ecover}
Let $(Y, d)$ be a compact metric space. For a given radius $\epsilon > 0$, a finite subset $Y' = \{y_1, \dots, y_p\} \subset Y$ is called an \emph{$\epsilon$-covering set} of $Y$ if
$
Y \subseteq \cup_{j=1}^p \mathbb{B}_\epsilon(y_j),
$
where $\mathbb{B}_\epsilon(y_j) = \{ y \in Y: d(y, y_j) \leq \epsilon \}$. The minimal cardinality $p$ among all such $\epsilon$-covering sets is called the \emph{covering numbers} of $Y$ \emph{w.r.t} $d$, which defined by  
\begin{equation*}
\mathcal{N}(Y, \epsilon) := \min \{ p \in \mathbb{N}: \exists \, Y'\text{ is an $\epsilon$-covering set of } Y\text{with }  |Y'| = p  \}.
\end{equation*}
\end{definition}   
Similarly, the covering number of the hypothesis set $\cH$ is denoted as $\mathcal{N}(\cH,\epsilon)$.
\begin{assumption}\label{assu:llip}
The loss function $\ell:\R^q\rightarrow\R$
is convex (possibly nonsmooth) and Lipschitz continuous with Lipschitz constant $L_\ell$ satisfying
\begin{equation}\label{philip}
|\ell(w_1)-\ell(w_2)|
\leq L_{\ell}\|w_1-w_2\|_\infty,\; \forall w_1, w_2 \in \R^q.
\end{equation}
\end{assumption}

\begin{assumption}\label{assu:bound}
There exists a constant $M_g >0$ such that for any $F \in \mathcal{H}$, $\theta\in \Theta$ and  $x\in X$
\begin{equation*}
\|\Exp_{\xi \sim \bP_{\theta}}[F(x;\xi)]-\Exp_{\xi \sim \bP_{\theta}}[F^\circ(x;\xi)]\|_\infty \leq M_g.
\end{equation*}
\end{assumption}

For a given function $F: X\times \Xi \to \R^q$, the defect function is defined by $L_{\bz}(F):={\cal E}(F)-{\cal E}_{{\bf z}}(F)$. To prove the Lipschitz continuity of $L_{\bz}$, we bound $|L_{{\bf z}}(F_1)-L_{{\bf z}}(F_2)|$ in Lemma~\ref{lem:Lz} for deriving generalization bounds and analyzing algorithmic convergence. The proof is provided in Appendix~\ref{app:lemLz}. 

\begin{lemma}\label{lem:Lz}
Under Assumptions \ref{assu:llip} and \ref{assu:bound}, the defect function $L_{\bz}$ is Lipschitz continuous over $\cH$. Specifically, for any $F_1,F_2\in\cH$ and a given data set ${\bf z}$, 
\begin{equation*}
|L_{{\bf z}}(F_1)-L_{{\bf z}}(F_2)| \leq 2L_{\ell}\|F_1-F_2\|_{\infty},
\end{equation*}
where $\|F_1-F_2\|_{\infty}:=\sup_{(x,\xi)\in X\times\Xi}\|F_1(x;\xi)-F_2(x;\xi)\|_\infty.$
\end{lemma}

\begin{assumption}\label{assu:cover}
For each  point $x_j \in X'$, there exists an open  neighborhood $\mathcal{N}_j$ around $x_j$ and a sufficiently small number $\Delta_j > 0$ such that for all  $F \in \mathcal{H}$,  $x \in \mathcal{N}_j$, $j \in [p]$, and $t \in [m]$, we have	\begin{equation}\label{eq:loccover}
\|\mathbb{E}_{\xi \sim \mathbb{P}_{\theta_t}}[F(x;\xi)] - \mathbb{E}_{\xi \sim \mathbb{P}_{\theta_t}}[F(x_j;\xi)]\|_\infty \leq \Delta_j. 
\end{equation}
Moreover, $X \subset \cup_{j=1}^p \mathcal{N}_j$.
\end{assumption}
\begin{remark}\label{remark:neighbound}
(i) It follows from the Heine-Borel theorem \citep{rudin1976principles} that Assumption~\ref{assu:cover} holds true if $F(\cdot; \xi)$ is continuous on $X$ for almost every $\xi \in \Xi$ \citep{shapiro2021lectures}. (ii)  If the trial points are randomly chosen from uniform distribution on $X$, then for any $\epsilon > 0$, the bound $\hat{\Delta} :=  \max_{j\in [p]} \Delta_j$ can be small enough such that $\hat{\Delta} \leq \epsilon$ whenever $|X'|$ is sufficiently large.        
\end{remark}

Let us denote $g(F,x,\theta):=\Exp_{\xi \sim \bP_{\theta}}[F(x;\xi)]-\Exp_{\xi \sim \bP_{\theta}}[F^\circ(x;\xi)] \in \mathbb{R}^d$. We define the empirical risk functional $\cR_\bz(F, x):=\frac{1}{m}\sum_{t=1}^m\ell(g(F,x,\theta_t))$ and the generalization risk functional  $\cR(F, x):=\Exp_{\theta \sim \mathbb Q}[\ell(g(F,x,\theta))]$. We establish the upper bound of $L_{\bz}(F)$ that bridges the relations of $\cR_\bz(F, x)$ and $\cR(F, x)$ in Lemma \ref{lem:lzbound} below. A complete proof is shown in Appendix \ref{app:lemlzbound}.

\begin{lemma}\label{lem:lzbound}
Under Assumptions \ref{assu:llip}-\ref{assu:cover}, for any $F\in\cH$, the following relations hold
\begin{equation}\label{eq:md1F1}
\displaystyle -L_{\bz}(F)=\cE_{\bz}(F)-\cE(F)\leq\sup_{x\in X} \left\{
\frac{1}{m}\sum_{t=1}^m \ell(g(F,x,\theta_t))-\Exp_{\theta \sim \mathbb Q} [\ell(g(F,x,\theta))]
\right\},
\end{equation}
and conversely,
\begin{equation}\label{eq:md1F2}
\displaystyle  L_{\bz}(F)=\cE(F)-\cE_{\bz}(F)\leq \sup_{x\in X} \left\{
\Exp_{\theta \sim \mathbb Q} [\ell(g(F,x,\theta))]- \frac{1}{m}\sum_{t=1}^m \ell(g(F,x,\theta_t))
\right\} + 2L_{\ell}\hat \Delta,
\end{equation}
where $\hat{\Delta} :=  \max_{j\in [p]} \Delta_j$.
\end{lemma}  

We state a bound for $\Pr[|L_{\bz}(F)|\leq\epsilon]$ for a fixed function $F\in\cH$ in the next Theorem \ref{theo:xbound}.

\begin{theorem}\label{theo:xbound}
Let Assumptions \ref{assu:llip}-\ref{assu:cover} be satisfied. Assume that for any $F \in \mathcal{H}$ and $\theta\in\Theta$, $g(F,\cdot,\theta)$ is Lipschitz continuous with constant $L$ in $x \in X$ uniformly in $\theta$. Then, for any $\epsilon > 0$, if $2L_\ell\hat{\Delta} \leq \epsilon/4$, the following bound holds
\begin{equation}\label{eq:Lzgenbound}
\Pr[|L_{\bz}(F)|\leq\epsilon] \geq 1 - 2\mathcal{N}\left(X, \frac{\epsilon}{16L_\ell L}\right) \cdot \exp\left( -\frac{m\epsilon^2}{128L_\ell^2 M_g^2} \right).
\end{equation}
\end{theorem}
{\bf Proof}.
For any $F \in \mathcal{H}$, define the deviation function between the empirical risk functional $\cR_\bz(F, x)$ and the generalization risk functional  $\cR(F, x)$  as
\begin{equation*}
D_F(x) := \cR_\bz(F, x) - \cR(F, x) = \frac{1}{m} \sum_{t=1}^m \ell\big(g(F, x, \theta_t)\big) 
- \mathbb{E}_{\theta \sim \bQ} \big[ \ell\big(g(F, x, \theta)\big) \big].
\end{equation*}
By Lemma~\ref{lem:lzbound}, we have 
$
|L_{\bz}(F)| \leq \sup_{x \in X} \big| D_F(x) \big| + 2 L_\ell \hat{\Delta}.
$
Under the condition $2L_\ell \hat{\Delta} \leq \epsilon/4$, the event $|L_{\bz}(F)| > \epsilon$ implies   $\sup_{x \in X} |D_F(x)| > \epsilon/2$. 	Hence, it suffices to bound
$
\Pr\left[ \sup_{x \in X} |D_F(x)| \geq \epsilon/2 \right].
$

For a set $Y \subset X$, let $\delta= \epsilon/4$, consider a $\delta/ 4L_\ell L $-net of $X$ with a covering number $p = \mathcal{N}(X, \delta/4L_\ell L)$. For any $x \in X$, there exists $x_j \in Y$ such that $\|x - x_j\| \leq \delta/4L_\ell L $. By the $L_\ell$-Lipschitz continuity of $\ell$ in Assumption~\ref{assu:llip}, we obtain uniformly in $\theta$ that
\begin{equation*}
|D_F(x) - D_F(x_j)| 
\leq 2L_\ell L \|x - x_j\| 
\leq  \delta/2,
\end{equation*}
where the first inequality is due to
the deviation function $D_F(x)$ is $2L_\ell L$-Lipschitz in $x$.

Hence, we can bound
$
\sup_{x \in X} |D_F(x)| 
\leq \max_{1 \leq j \leq p} |D_F(x_j)| + \delta/2.
$

To control $\max_j |D_F(x_j)|$, we apply Hoeffding's inequality. By Assumptions \ref{assu:llip} and \ref{assu:bound}, for all $(x, \theta) \in X \times \Theta$, we have 
$
|\ell(g(F, x, \theta))| \leq L_\ell  \|g(F, x, \theta)\|_\infty \leq L_\ell M_g.
$
Thus, for each fixed $x_j \in Y$, $D_F(x_j)$ is the average of $m$ i.i.d. real-valued random variables bounded in $[-L_\ell M_g, L_\ell M_g]$ since $\{\theta_t\}_{t=1}^m$ are i.i.d. samples from $\bQ$. Applying Hoeffding's inequality,
\begin{equation*}
\Pr\left[ |D_F(x_j)| \geq \delta/2 \right] 
\leq 2 \exp\left( -\frac{2m (\delta/2)^2}{(2L_\ell M_g)^2} \right) 
= 2 \exp\left( -\frac{m \delta^2}{8L_\ell^2 M_g^2} \right).
\end{equation*}
Taking the union bound on $Y$, we get
$
\Pr\left[ \max_{1 \leq j \leq p} |D_F(x_j)| > \frac{\delta}{2}\right] \leq 2 p \exp\left( -\frac{m \delta^2}{8 L_\ell^2 M_g^2} \right).
$
Combining these results and
substituting $\delta = \epsilon/4$ yields
\begin{equation*}
\Pr\left[ \sup_{x \in X} |D_F(x)| \geq \epsilon/2  \right] 
\leq 2 \cdot \mathcal{N}\left(X,  \frac{\epsilon}{16 L_\ell L} \right) 
\cdot \exp\left( -\frac{m \epsilon^2}{128L_\ell^2 M_g^2} \right),
\end{equation*}
which implies the desired bound.

\begin{lemma}\label{lem:Hsubsetupbound}
Assume that the hypothesis class $\cH$ can be covered by subsets $H_1, \dots, H_c$, that is, $\cH = H_1\cup \dots \cup H_c$. Then, for any $\epsilon>0$, the following upper bound holds
\begin{equation*}
\Pr\left[\sup_{F\in\cH}{|L_{\bz}(F)|\geq\epsilon}\right]\leq\sum_{i=1}^{c}\Pr\left[\sup_{F\in H_i}|L_{\bz}(F)|\geq\epsilon\right].
\end{equation*}
\end{lemma}

\begin{lemma}\label{lem:Hcoverupbound}
For any $\epsilon>0$, suppose that $\{F_1, \dots, F_c\}$ is an
$\epsilon / 4L_{\ell}$-net of $\cH$ with a covering number $c = \mathcal{N}(\cH, \epsilon / 4L_{\ell})$. Let $H_1, \dots, H_c$ be the balls of radius $\epsilon / 4L_{\ell}$ centered at $F_1, \dots, F_c$ covering $\cH$, respectively. Then, for all $i = 1, \dots, c$, it holds that
\begin{equation*}
\Pr\left[\sup_{F\in H_i}|L_\bz(F)|\geq\epsilon\right]\leq\Pr\left[|L_\bz(F_i)|\geq\frac{\epsilon}{2}\right].
\end{equation*}
\end{lemma}

The proof is provided in Appendix \ref{app:lemHsubsetupbound}, \ref{app:lemHcoverupbound}. Lemma~\ref{lem:Hcoverupbound} reduces the supremum over a covering ball to the evaluation at a single point, thereby facilitating the uniform deviation analysis based on a finite covering set. 

To extend the bound to families of functions, we proceed to bound the uniform deviation $\sup_{F\in \cH}|L_\bz(F)|$ in high-probability. 

\begin{theorem}\label{theo:gebound}
Assume that for any $F \in \mathcal{H}$ and $\theta\in\Theta$, $g(F,\cdot,\theta)$ is Lipschitz continuous with constant $L$ in $x \in X$ uniformly in $\theta$. If Assumptions \ref{assu:llip}-\ref{assu:cover} hold, then for all $\epsilon>0$, we have

\begin{equation}\label{eq:Hbound}
\Pr\left[\sup_{F\in \cH}|L_\bz(F)|\leq\epsilon\right]\leq 1 - 2\mathcal{N}\left(\cH,\frac{\epsilon}{4L_\ell}\right) \cdot \mathcal{N}\left(X, \frac{\epsilon}{32L_\ell L} \right) \cdot \exp\left( -\frac{m\epsilon^2}{512L_\ell^2 M_g^2} \right).
\end{equation}
\end{theorem}
{\bf Proof}.
Let \(\{F_1, \dots, F_c\} \subseteq \cH\) be an $\epsilon/4L_{\ell}$-net of $\cH$ with a covering number $c = \mathcal{N}(\cH, \epsilon/4L_{\ell})$. Define balls $H_i = \{F \in \cH : \|F - F_i\|_\infty \leq\epsilon/4L_{\ell}\}$, so that $\cH = \cup_{i=1}^c H_i$.

By Lemma \ref{lem:Hsubsetupbound}, we have
$
\Pr\left[\sup_{F\in \cH}|L_\bz(F)|\geq\epsilon\right] 
\leq \sum_{i=1}^c \Pr\left[\sup_{F\in H_i}|L_\bz(F)|\geq\epsilon\right].
$
By Lemma \ref{lem:Hcoverupbound}, for each $i \in [c]$, we have
$
\Pr\left[\sup_{F\in H_i}|L_\bz(F)|\geq\epsilon\right] 
\leq \Pr\left[|L_\bz(F_i)|\geq \epsilon/2 \right].
$
Thus, combining the above two 
bounds, we obtain
\begin{equation*}
\begin{array}{ll}
\Pr\left[\sup_{F\in \cH}|L_{\bz}(F)|\geq \epsilon \right]
&= 
\Pr\left[\sup_{F \in \cup_iH_i}|L_{\bz}(F)| \geq \epsilon \right] \\
&\leq\sum_{i=1}^c \Pr\left[|L_\bz(F_i)|\geq \frac{\epsilon}{2}\right]   \\	 
& \leq \mathcal{N}\left( \mathcal{H}, \frac{\epsilon}{4L_\ell} \right) \cdot2\mathcal{N}\left(X, \frac{\epsilon}{32L_\ell L} \right) \cdot \exp\left( -\frac{m\epsilon^2}{512L_\ell^2 M_g^2} \right),
\end{array}   
\end{equation*}
where the last inequality follows from (\ref{eq:Lzgenbound}). This completes the proof.

We denote by 
$
F_\bz:=F_{\bz,\cH} \in \argmin_{F\in\cH}\cE_{\bz}(F)$ and	$F_\cH \in \argmin_{F\in\cH}\cE(F),
$
the empirical minimizer under the observed data $\bz$ and the generalization minimizer. Although $F_\cH$ cannot be exactly computed, $F_\bz$ offers an approximation under finite samples. Thus, this raises the question of how well $F_{\bz}$ generalizes compared to $F_{\cH}$. 

For a given hypothesis set $\cH$, the error of a function $F\in\cH$ is $\cE_{\cH}(F):=\cE(F)-\cE(F_{\cH})$. Naturally, $\cE_{\cH}(F)\geq 0$ and the generalization error is defined as
\begin{equation}\label{samerr}
\begin{array}{ll}
\cE_{\cH}(F_{\bz})&:=\cE(F_\bz)-\cE(F_\cH)\\
&=\cE(F_\bz)-\cE_\bz(F_\bz)+\cE_\bz(F_\bz)-\cE_\bz(F_\cH)+\cE_\bz(F_\cH)-\cE(F_\cH)\\
&\leq \cE(F_{\bz})- \cE_{\bz}(F_{\bz})+\cE_{\bz} (F_{\cH})-\cE(F_{\cH}),
\end{array}
\end{equation}
where the last inequality is due to $\cE_{\bz}(F_{\bz})\leq\cE_{\bz} (F_{\cH})$. The probability generalization error bound of $\cE_{\cH}(F_{\bz})$ is given in next Theorem \ref{th:ehfzbound}.

\begin{theorem}\label{th:ehfzbound}
Assume that for any $F \in \mathcal{H}$ and $\theta\in\Theta$, $g(F,\cdot,\theta)$ is Lipschitz continuous with constant $L$ in $x \in X$ uniformly in $\theta$. Let Assumptions \ref{assu:llip}-\ref{assu:cover} be satisfied. Then for any $\epsilon >0$ with $2L_{\ell}\hat\Delta\leq\epsilon/2$,
\begin{equation*}
\begin{array}{ll}
\Pr[\cE_{{\cal H}}(F_{\bz})
\leq \epsilon]
&\geq \displaystyle\left[1-\mathcal{N}\left(\cH,\frac{\epsilon}{8 L_\ell}\right)\cdot 2\mathcal{N}\left(X, \frac{\epsilon}{64 L_\ell L} \right) \cdot \exp\left( -\frac{m\epsilon^2}{1024 L_\ell^2 M_g^2} \right)\right]\\[12pt]
&\displaystyle\quad\cdot\left[1 - 2\mathcal{N}\left(X, \frac{\epsilon}{32 L_\ell L} \right) \cdot \exp\left( -\frac{m\epsilon^2}{512 L_\ell^2 M_g^2} \right) \right].
\end{array}
\end{equation*}
\end{theorem}
{\bf Proof}. 	
The generalization error satisfies
$
\cE_{\cH}(F_{\bz})\leq \cE(F_{\bz})- \cE_{\bz}(F_{\bz})+\cE_{\bz} (F_{\cH})-\cE(F_{\cH}).
$
This decomposition directly implies the probability bound
\begin{equation}\label{eq:ge1}
\Pr[\cE_{\cH}(F_{\bz})\leq\epsilon]\geq \Pr[\cE(F_{\bz})- \cE_{\bz}(F_{\bz})\leq\epsilon/2]\cdot\Pr[\cE_{\bz} (F_{\cH})-\cE(F_{\cH})\leq\epsilon/2],
\end{equation}
which follows from bounds for $\cE(F_{\bz})- \cE_{\bz}(F_{\bz})$ and $\cE_{\bz} (F_{\cH})-\cE(F_{\cH})$. To analyze the second term, note that $-L_{\bz}(F_{\cH})=\cE_{\bz} (F_{{\cal H}})-\cE(F_{{\cal H}})$. Applying \eqref{eq:Lzgenbound} to $F_{\cH}$ with $\epsilon/2$, we obtain 
\begin{equation}\label{eq:ge2}
\Pr[\cE_{\bz} (F_{{\cal H}})-\cE(F_{{\cal H}}) \leq \epsilon/2]\geq  1-2\mathcal{N}\left(X, \frac{\epsilon}{32L_\ell L} \right) \cdot \exp\left( -\frac{m\epsilon^2}{512L_\ell^2 M_g^2} \right).
\end{equation}
For the first term, since $\cE(F_{\bz})\leq\sup_{F\in\cH}\cE(F)$ and $\cE_{\bz}(F_{\bz})=\min_{F\in\cH}\cE_{\bz}(F)$, it follows that
$
\cE(F_{\bz})-\cE_\bz(F_\bz)\leq \sup_{F \in \cH} \left\{ \cE(F)-\cE_\bz(F) \right\}=\sup_{F \in \cH} L_\bz(F),
$
and combining this with the uniform convergence result \eqref{eq:Hbound}  yields,
\begin{equation}\label{eq:ge3}
\Pr[\cE(F_{\bz})-\cE_\bz(F_\bz) \leq \epsilon/2 ]
\geq 1-\mathcal{N}\left(\cH,\frac{\epsilon}{8L_\ell}\right)\cdot2\mathcal{N}\left(X,  \frac{\epsilon}{64L_\ell L} \right) \cdot \exp\left( -\frac{m\epsilon^2}{1024L_\ell^2 M_g^2} \right).
\end{equation}
By integrating the bounds from \eqref{eq:ge1}, \eqref{eq:ge2} and \eqref{eq:ge3}, we conclude the desired results.

\begin{remark}
Theorem~\ref{th:ehfzbound} provides a high-probability bound for $\mathcal{E}_\mathcal{H}(F_\bz)$, which measures how well the empirical minimizer $F_\bz$ approximates the true $F^\circ$.  In addition, assume that for all $F \in \cH$ and $\theta \in \Theta$, the expected value $f(\cdot, \theta) := \Exp_{\xi \sim \bP_\theta}[F(\cdot; \xi)]$ is Lipschitz continuous with constant $L_f$ over $X$ uniformly. If set $X'$ is a $\frac{\epsilon}{4 L_\ell L_f}$-covering set of $X$, then the condition $2 L_\ell \hat{\Delta} \leq \epsilon /2$ holds true. 
\end{remark}

\section{MSPCG Algorithm}\label{sec:algoMSPCG}
In this section, we reformulate the ERM problem \eqref{eq:ermf} as a finite-dimensional parameterized nonsmooth stochastic compositional minimax problem. To solve the corresponding problem, we develop a mini-batch stochastic projected compositional gradient descent ascent (MSPCG) algorithm.

Specifically, we restrict the stochastic function $F(x;\xi)$ to a parametric family $G(x,\beta;\xi)$ with $\beta$ in a compact convex set $\cB$, inducing the hypothesis class
$
\cH:=\{\, G(x,\beta;\xi)\in\R^q: \beta \in \cB \,\}, \forall x \in X \subset \R^n, \forall \xi \in \Xi \subset \R^{d}.
$
Then, we have 
\begin{equation}\label{eq:p1}
\displaystyle\min_{\beta\in\cB}\max_{x\in X'}\frac{1}{m} \sum_{t=1}^m\ell(\Exp_{\xi\sim \bP_{\theta_t}}[G(x,\beta;\xi)]-\Exp_{\xi\sim \bP_{\theta_t}}[F^\circ(x;\xi)]),
\end{equation}	
where $X':=\{x_1,\cdots,x_p\}$ is a finite set ($p < \infty$), maximization over $x \in X'$ is equivalent to linear programming over the simple simplex set
$\Lambda:=\{\lambda\in\R^p:\sum_{j=1}^p\lambda_j=1,\, \lambda\geq 0\}$.	Thus, we obtain the following equivalent stochastic compositional minimax optimization
\begin{equation}\label{eq:minmaxmodel} 
\min_{\beta\in\cB}\max_{\lambda\in\Lambda} \cL(\beta,\lambda) := \sum_{j=1}^p\lambda_j \frac{1}{m} \sum_{t=1}^m\ell(\Exp_{\xi\sim \bP_{\theta_t}}[G(x_j,\beta;\xi)]-\Exp_{\xi\sim \bP_{\theta_t}}[F^\circ(x_j;\xi)]), 
\end{equation}
We denote by $G(x_j,\theta_t, \beta) := \Exp_{\xi\sim \bP_{\theta_t}}[G(x_j, \beta; \xi)]$,  $f^\circ(x_j,\theta_t):=\Exp_{\xi\sim \bP_{\theta_t}}[F^\circ(x_j;\xi)]$ and the inner function $g_{j,t}(\beta) := \Exp_{\xi\sim \bP_{\theta_t}}[G(x_j,\beta;\xi)]-\Exp_{\xi\sim \bP_{\theta_t}}[F^\circ(x_j;\xi)]$.
For all $j\in[p]$, $t\in[m]$, let $G:\R^n\times\cB\times\R^m\rightarrow\R^q$ and $F^\circ:\R^n\times\R^m\rightarrow\R^q$ be
measurable and integrable \emph{w.r.t} the distribution $\bP_{\theta_t}$. 
The composite objective function $\cL(\cdot,\lambda):\cB\rightarrow\R$ is convex in $\beta$ for any $\lambda\in\Lambda$. The following lemmas can be directly presented.

\begin{lemma}[Bounded subgradient]\label{lem:subgradbound}
If Assumption~\ref{assu:llip} holds, then for any $w \in \R^q$, its subdifferential satisfies
$
\|\zeta\| \le L_\ell, \; \forall \zeta \in \partial \ell(w).
$
\end{lemma}

\begin{lemma}[Interchangeability]\citep{shapiro2021lectures}\label{lem:sin} 
If $G(x_j,\cdot;\xi_t)$ is continuously differentiable at $\beta_0$ for almost every $\xi_t$. And there exists a positive valued random variable $C(\xi)$ such that $\Exp[C(\xi)] < + \infty$, and for all $\beta_1, \beta_2$ in a neighborhood of $\beta_0$ and almost every $\xi \in \Omega$, $|G(x_j,\beta_1;\xi_t) - G(x_j,\beta_2;\xi_t) | \leq C(\xi) \|\beta_1 -\beta_2\|$. Then, the expectation and differentiation operators can be interchanged, i.e.,
$
\nabla_\beta\Exp_{\xi_t}[G(x_j,\beta;\xi_t)] = \mathbb{E}_{\xi_t}[\nabla_\beta G(x_j, \beta; \xi_t)].
$	
\end{lemma}
\begin{lemma}[Subdifferential chain rule]\citep[Theorem~10.6]{rockafellar2009variational}\label{lem:subdifchain}
If Assumption~\ref{assu:llip} holds and  $g_{j,t} : \cB \to \mathbb{R}^q $ is continuously differentiable. Then, the subdifferential of the composite function $ \ell \circ g_{j,t} : \cB \to \mathbb{R} $ satisfies
$
\partial(\ell \circ g_{j,t})(\beta) =\nabla{g_{j,t}} (\beta) \cdot \partial \ell(g_{j,t}(\beta)),
$
where $\nabla{g_{j,t}}(\beta)$
is the transpose of the Jacobian matrix of the vector-valued inner function \( g_{j,t} \) evaluated at \( \beta \), and the convex subdifferential \( \partial \ell(g_{j,t}(\beta)) \).
\end{lemma}

We begin with formalizing the underlying stochastic process. Our subsequent algorithm requires estimating the inner function values and their gradients, which involves generating random sequences. These include iterates $\{\beta^{k}\}$ and $\{\lambda^k\}$, inner deviation function value estimators $\{w^{k}_{j,t}\}$, and composite gradient estimators $\{v^k\}$ and $\{s^k\}$, all defined in a probability space $(\Omega,\cF,\bP)$, for all $j\in[p]$, $t\in[m]$. We define a filtration $\{\cF_k\}_{k\geq 0}$ that represents the information available up to iteration $k$, where each $\{\cF_k\}$ is the $\sigma$-algebra generated by   
\begin{equation*}
\begin{array}{ll}
\mathcal{F}_k \coloneqq \sigma( 
\beta^0, \dots, \beta^{k}, \, \lambda^0, \dots, \lambda^{k}, \, w^0_{j,t}, \dots, w^{k}_{j,t},\, v^0, \dots, v^{k-1}, \, s^0, \dots, s^{k-1}	).
\end{array}
\end{equation*}
Note that the variables $\beta^{k+1}$ and $\lambda^{k+1}$ are generated using information contained in $\cF_k$, hence they are $\cF_k$-measurable. In contrast, the estimators $w^{k+1}_{j,t},v^{k}$ and $s^{k}$ are computed after updates to $\beta^{k+1}$ and $\lambda^{k+1}$, and thus are included in $\cF_{k+1}$.
Given a random sample $\xi \sim \bP_{\theta_t}$, an iterate point $\beta$, and mini-batches with i.i.d. $\cC$, $\tilde{\cC}$ (of sizes $|\cC|$ and $|\tilde{\cC}|$), the mini-batch estimates for the value and gradient of the inner function are defined by
\begin{equation}\label{eq:barG}
\bar{G}(x_j, \beta;\cC)=\frac{1}{|\cC|}\sum_{\xi\in\cC}{G(x_j,\beta;\xi)},   \quad \overline{\nabla_\beta G}(x_j, \beta;\tilde{\cC})=\frac{1}{|\tilde{\cC}|}\sum_{\xi\in\tilde{\cC}}{\nabla_\beta G(x_j,\beta;\xi)}. 
\end{equation}
Let $\Exp_k[\cdot]$ denote the expectation conditioned on $\mathcal{F}_k$. We next introduce standard assumptions commonly used in stochastic compositional optimization.

\begin{assumption}\label{assumain}
For any $x_j\in X'$, $j\in[p]$, and i.i.d. samples $\xi^m=\{\xi_t\}_{t=1}^m$ drawn from the distribution $\bP_{\theta_t}$ for all $t\in[m]$, we assume that the following conditions hold.
\begin{itemize}

\item[(i)] (Bounded variance.) There exists a constant $U_G>0$ such that for any $\beta \in \cB$, 
\begin{equation*}\Exp_{\xi_t \sim \bP_{\theta_t}}[\|G(x_j,\beta;\xi_t)-G(x_j,\theta_t,\beta)\|^2]\leq U_G^2.
\end{equation*}

\item[(ii)](Unbiased gradient and bounded second moment.) There exists a constant $V_G>0$ such that for any $\beta\in\cB$,
\begin{equation*}
\Exp_{\xi_t \sim \bP_{\theta_t}}[\nabla_\beta G(x_j,\beta;\xi_t)]=\nabla_\beta G(x_j,\theta_t,\beta),\quad \Exp_{\xi_t \sim \bP_{\theta_t}}[\|\nabla_\beta G(x_j,\beta;\xi_t)\|^2]\leq V_G^2.
\end{equation*}		
\item[(iii)] There exists a constant $D_g>0$ such that $\forall \beta\in\cB$, $\|G(x_j, \theta_t, \beta) - f^\circ(x_j, \theta_t)\|^2 \leq D_g^2.$
\end{itemize}
\end{assumption}	
\begin{remark}\label{remark:ass}
\begin{itemize}
\item[]
\item[(i)] By Assumption~\ref{assumain}~(i) and $\bar{G}(x_j, \beta^k;\cC):= \frac{1}{|\cC|} \sum_{\xi_t\in\cC} G(x_j, \beta^k; \xi_t)$ defined in (\ref{eq:barG}), we have
$
\Exp_k[\|\bar{G}(x_j, \beta^k;\cC)-G(x_j,\theta_t,\beta^k)\|^2]\leq U_G^2/|\cC|
$. Applying the triangle inequality and  Assumption~\ref{assumain}~(iii) yields

\begin{equation}
\begin{array}{ll}
\mathbb{E}_k[\|\bar{G}(x_j, \beta^k; \cC) - f^\circ(x_j, \theta_t)\|^2]  
\leq 2 U_G^2 / |\cC| + 2 D_g^2. \label{eq:batch_bound}
\end{array}	
\end{equation}

\item[(ii)] Assumption \ref{assumain} (ii) implies that the variance is bounded, i.e. $\forall \beta\in\cB$, we have
\begin{equation*}
\Exp_{\xi_t \sim \bP_{\theta_t}}[\|\nabla_\beta G(x_j, \beta;\xi_t)-\nabla_\beta G(x_j,\theta_t,\beta)\|^2]  \leq V^2_G.
\end{equation*}
We further derive
$
\|\nabla_\beta G(x_j,\theta_t,\beta)\|^2 \leq \Exp_{\xi_t \sim \bP_{\theta_t}}[\|\nabla_\beta G(x_j, \beta;\xi_t)\|^2]\leq V^2_G
$
by Jensen's inequality. It implies that $G(x_j,\theta_t,\beta)$ is $V_G$-Lipschitz continuous.
\end{itemize}
\end{remark}		
A detailed MSPCG algorithmic framework is presented as Algorithm~\ref{alg:MSPCG}.

\begin{algorithm}[htbp]
\caption{Mini-batch Stochastic Projected Compositional Gradient descent ascent (MSPCG)}
\begin{algorithmic}[1]
\State \textbf{Input:} The initial points $(\beta^0,\lambda^0) \in \mathcal {B}\times \Lambda$, $w^0_{j,t} ={\bf 0}\in\R^q, \forall j \in [p], t \in [m]$, step sizes $\{\alpha_k\}, \{\gamma_k\}\subset(0,1]$, mini-batch sizes $|\cC|, |\tilde{\cC}|$.
\State \textbf{Output:} Sequences $\{\beta^k\}$, $\{\lambda^k\}$.

\State \textbf{for} $k = 0, 1, 2, \cdots$ \textbf{do}
\State \quad \textbf{for} $j = 1,\cdots,p$, and $t = 1,\cdots,m$ \textbf{do}
\State \qquad Sample $\{\vartheta_t^{k,c} \sim \mathbb{P}_{\theta_t}\}_{c=1}^{|\cC|}$ and compute
$\bar{G}(x_j, \beta^k;\cC) = \frac{1}{|\cC|} \sum_{c=1}^{|\cC|} G(x_j, \beta^k; \vartheta_t^{k,c}).$
\State \qquad Update $w^{k+1}_{j,t}$
\begin{equation}\label{eq:wminicorr}
w^{k+1}_{j,t} = (1 - \gamma_k)\left(w^{k}_{j,t}+\bar{G}(x_j, \beta^k;\cC)-\bar{G}(x_j, \beta^{k-1};\cC)\right) + \gamma_k \left( \bar{G}(x_j, \beta^k;\cC) - f^\circ(x_j;\theta_{t})\right)
\end{equation}

\State \qquad Sample $\{\xi_t^{k,c}\sim \mathbb{P}_{\theta_t}\}_{c=1}^{\tilde{\cC}}$ and update $\overline{\nabla_\beta G}(x_j, \beta^k;\tilde{\cC}) = \frac{1}{|\tilde{\cC}|} \sum_{c=1}^{|\tilde{\cC}|} \nabla_\beta G(x_j, \beta^k; \xi_t^{k,c})$.

\State \qquad Choose a subgradient  $\zeta^{k+1}_{j,t} \in \partial \ell(w^{k+1}_{j,t})$ and compute (the stochastic compositional gradient estimator \emph{w.r.t} $\beta$ and $\lambda$)
\begin{equation}\label{eq:Lgrabeta}
v^{k} = \sum_{j=1}^p \frac{\lambda_j^k}{m} \sum_{t=1}^m \overline{\nabla_\beta G}(x_j, \beta^k;\tilde{\cC})\cdot \zeta^{k+1}_{j,t},  
\end{equation}
\begin{equation}\label{eq:Lgralambda}
s^{k} = \frac{1}{m} \hat{w}^{k+1},\;  \text{where}\;\hat{w}^{k+1}_j = \sum_{t=1}^m \ell(w^{k+1}_{j,t}).
\end{equation}
\State \quad \textbf{end for}
\State \quad Update $\beta$ and $\lambda$.
\begin{equation}\label{eq:beta}
\begin{array}{ll}
\beta^{k+1} = \Pi_{\mathcal{B}} \left( \beta^k - \alpha_k v^{k} \right),
\end{array}
\end{equation}
\begin{equation}\label{eq:lambda}
\begin{array}{ll}
\lambda^{k+1} = \Pi_{\Lambda} \left( \lambda^k + \alpha_k s^{k} \right).
\end{array}
\end{equation}		
\State \textbf{end for}
\end{algorithmic}

\label{alg:MSPCG}
\end{algorithm}
\begin{remark} Let us give some remarks on Algorithm \ref{alg:MSPCG}, $\forall j\in[p]$ and $\forall t\in[m]$:
\begin{itemize}
\item[(i)] For the composite term $\ell(G(x_j,\theta_t, \beta) -f^\circ(x_j;\xi_t))$ in problem \eqref{eq:minmaxmodel}, 
the stochastic gradient $
\nabla_\beta G(x_j, \beta; \xi_t) \cdot \partial \ell(G(x_j, \beta; \xi_t) - F^\circ(x_j; \xi_t))$ is biased, i.e., 
\begin{equation*}
\begin{array}{ll}
\Exp_{\xi_t}[\nabla\ell( G(x_j,\beta;\xi_t) - F^\circ(x_j;\xi_t))]
\neq
\nabla \ell(G(x_j,\theta_t, \beta) -f^\circ(x_j;\xi_t)).
\end{array}
\end{equation*}
\item[(ii)] To achieve a better bias-variance trade-off, we introduce a estimator $w_{j,t}^{k+1}$ for the inner function $g_{j,t}(\beta^k)$ by using  mini-batch in the corrected moving average \eqref{eq:wminicorr} \citep{chen2021solving}. Additionally, the gradient update (\ref{eq:Lgrabeta}) employs an unbiased stochastic gradient estimator 
\begin{equation*}
\Exp[ \overline{\nabla_\beta G}(x_j, \beta^k;\tilde{\cC})\cdot \zeta^{k+1}_{j,t}] \in \partial_\beta \cL(\beta, \lambda), \; \text{where\;} \Exp[\zeta^{k+1}_{j,t}]\in\partial \ell(w_{j,t}^{k+1})
\end{equation*}
\end{itemize}		
\end{remark}

\section{Auxiliary Results of MSPCG}\label{sec:proper}
To characterize the asymptotic convergence and expected convergence rate of Algorithm \ref{alg:MSPCG}, we introduce auxiliary lemmas for estimation variance and iteration sequences in this section. We first establish the key inequalities that characterize the iterate sequence $\{(w^k,\beta^k,\lambda^k)\}_{k\geq 0}$ in Lemma \ref{lem:bounds} and the detailed proof is presented in Appendix~\ref{app:lembounds}. 
\begin{lemma}\label{lem:bounds}
Suppose that Assumption \ref{assumain} holds and $\{(w^k,\beta^k,\lambda^k)\}_{k\geq 0}$ is the sequence generated by Algorithm \ref{alg:MSPCG}. Then 

(i) The following bounds hold
\begin{equation}\label{eq:bound1}	
\Exp_k[\|w^{k+1}_{j,t}\|^2]\leq(1-\gamma_k^2)\|w^{k}_{j,t}\|^2 +\gamma_k^{-1}V_G^2\|\beta^k-\beta^{k-1}\|^2 + \gamma_k({2U_G^2}/{|\cC|} + 2D_g^2),
\end{equation}
\begin{equation}\label{eq:boundbetak}
\Exp_k[\|\beta^{k+1}-\beta^k\|^2]\leq m^{-1}pL_{\ell}^2V_G^2\alpha_k^2 / |\tilde{\cC}|,
\end{equation}
\begin{equation}
\begin{array}{ll} \label{eq:boundlambdak}
&\Exp_k[\|\lambda^{k+1}-\lambda^k\|^2]  \\ 
&\leq\frac{L_{\ell}^2\alpha_k^2(1-\gamma_k^2)}{m^2}\sum_{j,t} \|w^{k}_{j,t}\|^2 +   \frac{p L_\ell^2V_G^2\alpha_k^2\gamma_k^{-1} }{m}\|\beta^k-\beta^{k-1}\|^2 + \frac{p L_\ell^2\alpha_k^2\gamma_k}{m}    \left(2 U_G^2 /|\cC| + 2 D_g^2\right).
\end{array}
\end{equation}

(ii)
Furthermore, if $\sum_{k=1}^{\infty}\alpha_{k-1}^2\gamma_k^{-1}<\infty$, then
$\sum_{k=1}^{\infty}\gamma_k^{-1}\|\beta^k-\beta^{k-1}\|^2<\infty$ \emph{w.p.1}.
\end{lemma}

The recursive error of the stochastic estimates of the inner deviation function values is bounded as shown in Lemma~\ref{lem:wk} with a complete proof provided in Appendix~\ref{app:lemwk}.
\begin{lemma}\label{lem:wk}
Suppose that Assumption \ref{assumain} holds, $\{\beta^k\}$ and $\{w^k\}$ are the sequences generated by Algorithm \ref{alg:MSPCG}. Then the following statements are valid. \\
(i) We have 
\begin{equation}\label{eq:w1}
\begin{array}{ll}
&\Exp_k[\|w^{k+1}_{j,t}-(G(x_j,\theta_t,\beta^{k}) - f^\circ(x_j,\theta_{t}))\|^2] \\
&\leq (1-\gamma_k)\|w^{k}_{j,t}-(G(x_j,\theta_t,\beta^{k-1}) - f^\circ(x_j,\theta_{t}))\|^2 +2\gamma_k^2 U_G^2/|\cC| +\gamma_k^{-1}V_G^2\|\beta^{k}-\beta^{k-1}\|^2.
\end{array}
\end{equation}
(ii) If the step sizes $\{\alpha_k\}$ and $\{\gamma_k\}$ satisfy 
$
\sum_{k=1}^{\infty}\alpha_{k-1}^2\gamma_k^{-1}<\infty \, \text{and}\, \sum_{k=1}^{\infty}\gamma_k^{2}<\infty, 
$
then there exists a finite positive constant $D_w$ such that for all $k\geq1$,
\begin{equation}\label{eq:w2}
\Exp[\|w_{j,t}^{k+1}-(G(x_j,\theta_t,\beta^{k}) - f^\circ(x_j,\theta_{t}))\|^2]\leq D_w.
\end{equation}
\end{lemma}

Next, we give two lemmas for estimating the bounds of $\beta^k$ and $\lambda^k$, respectively. The proof is presented in Appendix~\ref{app:lembetak} and~\ref{app:lemlambdak}.
\begin{lemma}\label{lem:betak}
Suppose that Assumption \ref{assumain} holds. For any $\beta\in\cB$, we have
\begin{equation*}
\begin{array}{ll}
\Exp_k[\|\beta^{k+1}-\beta\|^2]  			
&\leq (1+2m^{-1}pV_G^2\alpha_k^2\gamma_k^{-1})\|\beta^k-\beta\|^2-2\alpha_k(\beta^k-\beta)^\top \nabla_{\beta}\cL(\beta^k,\lambda^k)\\
&\quad+\frac{\gamma_kL_{\ell}^2}{2}\sum_{j,t} \Exp_k[\|w^{k+1}_{j,t} - (G(x_j,\theta_t,\beta^{k}) - f^\circ(x_j,\theta_{t}))\|^2] + \frac{pL_{\ell}^2V_G^2}{m|\tilde{\cC}|}\alpha_k^2. 
\end{array}
\end{equation*}
\end{lemma}
\begin{lemma}\label{lem:lambdak}
Suppose that Assumption \ref{assumain} holds. For any $\lambda\in\Lambda$, we have
\begin{equation*}
\begin{array}{ll}
&\Exp_k[\|\lambda^{k+1}-\lambda\|^2]  \\
&\leq  (1+2m^{-1}p\alpha_k^2\gamma_k^{-1})\|\lambda^k-\lambda\|^2\\
&\quad+  \frac{L_{\ell}^2\alpha_k^2(1-\gamma_k^2)}{m^2}\sum_{j,t}\|w^{k}_{j,t}\|^2 +   \frac{p L_\ell^2V_G^2\alpha_k^2\gamma_k^{-1} }{m}\|\beta^k-\beta^{k-1}\|^2 + \frac{p L_\ell^2\alpha_k^2\gamma_k}{m}    \left(\frac{2 U_G^2}{|\cC|} + 2 D_g^2\right) \\
&\quad+  2\alpha_k(\cL(\beta^k,\lambda^k)-\cL(\beta^k,\lambda))+\frac{\gamma_kL_{\ell}^2}{2} \sum_{j,t} \Exp_k[\|w^{k+1}_{j,t}-(G(x_j,\theta_t,\beta^{k}) - f^\circ(x_j,\theta_{t}))\|^2]. 
\end{array}
\end{equation*}
\end{lemma}

Let $Z^*$ be the set of saddle points of $\cL$.  For any $z^*=(\beta^*,\lambda^*)\in Z^*$, it holds that
\begin{equation}\label{eq:saddle}
\cL(\beta^*,\lambda)\leq\cL(\beta^*,\lambda^*)\leq\cL(\beta,\lambda^*),\quad \forall(\beta,\lambda)\in \cB\times\Lambda.
\end{equation}
For any $z=(\beta,\lambda)\in Z^*$, define
$	\partial^*\cL(z)=\partial_\beta\cL(z)\times\partial_\lambda[-\cL](z).
$
Then, the saddle point $z^*$ satisfies the first-order optimality condition 	$0\in\nabla^*\cL(z^*)+\mathcal{N}_{\cB\times\Lambda}(z^*)$ of the problem (\ref{eq:minmaxmodel}),
where $\nabla^*\cL(z^*)=\left[
\begin{matrix}
\nabla_\beta\cL(z^*) \\
-\nabla_\lambda\cL(z^*) \\
\end{matrix}
\right]\in\partial^*\cL(z)$, with $\nabla_\beta\cL(z^*)\in\partial_\beta\cL(z^*)$, $-\nabla_\lambda\cL(z^*)\in\partial_\lambda[-\cL](z^*)$.

As shown in next Lemma \ref{lem:opso}, the optimality error $\|z^k-z^*\|$ of MSPCG is also closely related to the estimation error $\|w^{k+1}_{j,t}-(G(x_j,\theta_t,\beta^{k}) - f^\circ(x_j,\theta_{t}))\|$. The proof is given in Appendix~\ref{app:lemopso}.

\begin{lemma}\label{lem:opso}
Under Assumption \ref{assumain}, assume that $\cL(\beta,\lambda)$ is convex \emph{w.r.t} $\beta$ for any $\lambda\in\Lambda$ and concave \emph{w.r.t} $\lambda$ for any $\beta\in\cB$. Let $z^*=(\beta^*,\lambda^*) \in Z^*$. Then the sequence $\{(\beta^k,\lambda^k,w^k)\}$ generated by MSPCG satisfies
\begin{equation}\label{lem:saddle}
\begin{array}{ll}
&\Exp_k[\|(\beta^{k+1},\lambda^{k+1})-(\beta^*,\lambda^*)\|^2]   \\ [4pt]
&\leq (1+\max(V_G^2,1)2m^{-1}p\alpha_k^2\gamma_k^{-1})\|(\beta^{k},\lambda^{k})-(\beta^*,\lambda^*)\|^2  \\ [4pt]
&\quad -  2\alpha_k(\cL(\beta^k,\lambda^*)-\cL(\beta^*,\lambda^k))+\gamma_kL_{\ell}^2 \sum_{j,t} \Exp_k [\|w^{k+1}_{j,t}-(G(x_j,\theta_t,\beta^{k}) - f^\circ(x_j,\theta_{t}))\|^2]  \\[4pt]
&\quad +  \frac{pL_{\ell}^2V_G^2}{m|\tilde{\cC}|}\alpha_k^2 + \frac{L_{\ell}^2\alpha_k^2(1-\gamma_k^2)}{m^2} \sum_{j,t} \|w^{k}_{j,t}\|^2 +   \frac{p L_\ell^2V_G^2\alpha_k^2\gamma_k^{-1} }{m}\|\beta^k-\beta^{k-1}\|^2    \\[4pt]
&\quad +  \frac{p L_\ell^2\alpha_k^2\gamma_k}{m}  (\frac{2 U_G^2}{|\cC|} + 2 D_g^2 ).
\end{array}
\end{equation}
\end{lemma}

\section{Convergence Analysis of MSPCG}\label{sec:converge}

In this section, we proceed to give the main convergence results of the proposed MSPCG, including almost sure convergence and expected convergence rates. Let us first discuss how MSPCG converges almost surely to an optimal solution of the stochastic minimax problem \eqref{eq:minmaxmodel} based on the above lemmas in Section \ref{sec:proper}.	

We use the Robbins-Siegmund Lemma \ref{lem:CSCL} in Appendix~\ref{app:lemCSCL} on a nonnegative almost coupled supermartingale \cite{robbins1971convergence} and present the following almost sure convergence theorem of the sequences generated by
MSPCG, with a detailed proof in Appendix~\ref{app:thas}.
\begin{theorem}\label{th:as}
Suppose that Assumption~\ref{assumain} holds, and for any $\lambda \in \Lambda$, the objective function $\cL(\beta, \lambda)$ is convex \emph{w.r.t} $\beta$. Assume that the step size sequences $\{\alpha_k\}$ and $\{\gamma_k\}$ satisfy
\begin{equation}\label{eq:stepsizes}
\alpha_k\geq\alpha_{k+1},\quad \sum_{k=0}^{\infty}\alpha_k=\infty,\quad\sum_{k=0}^{\infty}\gamma_k=\infty, \quad \sum_{k=0}^{\infty}\left(\alpha_k^2+\gamma_k^2+\frac{\alpha_k^2}{\gamma_{k}}\right)<\infty.
\end{equation}
Then, the sequence $\{(\beta^k,\lambda^k)\}$  generated by MSPCG converges almost surely to a point in $Z^*$. Moreover, for all $j\in[p]$, $t\in[m]$, we have $
w^{k}_{j,t} - ( G(x_j, \theta_t, \beta^{k-1}) - f^\circ(x_j, \theta_t) ) \to 0$ \emph{a.s}.
\end{theorem}
\begin{remark}
Theorem \ref{th:as} shows that $w^{k+1}_{j,t}$ is a stochastic approximation of $g_{j,t}(\beta^{k})$. It implies that the term $\sum_{j,t}\frac{\lambda_j^k}{m} \overline{\nabla_\beta G}(x_j, \beta^k;\tilde{\cC})\cdot \zeta^{k+1}_{j,t}, \, \forall\zeta_{j,t}^{k+1} \in \partial\ell(w^{k+1}_{j,t}) 
$ in (\ref{eq:Lgrabeta}) is a stochastic approximation of 
$\nabla_{\beta}\cL(\beta^k,\lambda^k) = \sum_{j,t} \frac{\lambda^k_j}{m} \nabla_\beta g_{j,t}(\beta^k) \cdot\nu_{j,t}^k, \, \forall \nu_{j,t}^k\in\partial\ell(g_{j,t}(\beta^k))$,
where $\nabla_\beta g_{j,t}(\beta^k)= \mathbb{E}_{\xi_t}[\nabla_\beta G(x_j, \beta; \xi_t)]$ is approximated by  $\overline{\nabla_\beta G}(x_j, \beta^k;\tilde{\cC})$, and $\nu_{j,t}^k\in\partial\ell(g_{j,t}(\beta^k))$ is approximated by $\zeta_{j,t}^{k+1}\in\partial\ell(w^{k+1}_{j,t})$.  Similarly, the term $\frac{1}{m} \hat{w}_j^{k+1}$ in (\ref{eq:Lgralambda}) with $\hat{w}_j^{k+1} := \sum_{t=1}^m \ell(w_{j,t}^{k+1})$ is a stochastic approximation of
$
\left[ \nabla_\lambda \mathcal{L}(\beta^k, \lambda^k) \right]_j = \frac{1}{m} \sum_{t=1}^m \ell(g_{j,t}(\beta^k)).
$	
\end{remark}

\begin{remark}\label{rem:bound}
Since $\mathcal{B}$ and $\Lambda$ are compact, the sequence $\{z^k = (\beta^k, \lambda^k)\}$ is uniformly bounded, and for some constant $D_z > 0$,
\begin{equation}\label{eq:saddbound}
\Exp[\|(\beta^k,\lambda^k)-(\beta^*,\lambda^*)\|^2]\leq D_z,\quad \forall k\geq1.
\end{equation}
\end{remark}

Following the saddle-point condition \eqref{eq:saddle} and for $(\beta^*,\lambda^*) \in Z^*$, we have that
$\epsilon_\cL(\beta,\lambda)=\cL(\beta,\lambda^*)-\cL(\beta^*,\lambda)\geq 0, \; \forall(\beta,\lambda)\in \cB\times\Lambda.
$
The point $(\beta,\lambda) \in Z^*$ if and only if $\epsilon_\cL(\beta,\lambda) = 0$. Thus, $\epsilon_\cL(\beta,\lambda)$ can be seen as a minimax optimality gap at $(\beta,\lambda)$. Below we study the expected convergence rates of $\cL(\tilde{\beta}^k,\lambda^*)-\cL(\beta^*,\tilde{\lambda}^k)$, the averaged iterates $(\tilde{\beta}^k,\tilde{\lambda}^k)$ is defined by
\begin{equation}\label{eq:aveite}
\tilde{\beta}^k=\frac{1}{N_k}\sum_{t=k-N_k}^k\beta^t,\quad  \tilde{\lambda}^k=\frac{1}{N_k}\sum_{t=k-N_k}^k\lambda^t,
\end{equation}
where $N_k=\lceil k/2 \rceil$ for all $k$.

\begin{theorem}\label{theo:rate1}
Under Assumption \ref{assumain} and $\cL(\beta,\lambda)$ is convex \emph{w.r.t} $\beta$ for any $\lambda\in\cL$. Let the step sizes be $\alpha_k=k^{-a}$ and $\gamma_k=k^{-b}$, where $a,b$ are scalars in $(0,1)$. Then

(i) The averaged iterates generated by Algorithm \ref{alg:MSPCG} satisfies
\begin{equation}
\begin{array}{ll}
&\Exp[\cL(\tilde{\beta}^k,\lambda^*)-\cL(\beta^*,\tilde{\lambda}^k)] \\
&\leq \Bigg(k^{a-1}D + \left(\max(V_G^2,1)2m^{-1}pD +\frac{2p^2L_{\ell}^2V_G^4}{|\tilde{\cC}|}\right)k^{b-a}(\log k)^{1_{a=b+1}} \\
&\quad + \left(\frac{pL_{\ell}^2V_G^2}{m|\tilde{\cC}|}+\frac{2pL_{\ell}^2D_g^2}{m}\right)k^{-a}(\log k)^{1_{a=1}} + \left(\frac{p^2L_{\ell}^4V_G^4}{m^2|\tilde{\cC}|} + \frac{2p^2L_{\ell}^4V_G^4}{m^2|\tilde{\cC}|}\right)k^{-3a+b}(\log k)^{1_{b=3a-1}}   \\   
&\quad + \frac{4pL_{\ell}^2U_G^2}{m|\cC|}k^{-a-2b}(\log k)^{1_{a=1-2b}} + \frac{p L_\ell^2}{m} \left(\frac{2 U_G^2}{|\cC|}+ 2 D_g^2\right) k^{-a-b}(\log k)^{1_{a=1-b}}   
\\ 
&\quad + \frac{4mpL_\ell^2U_G^2}{|\cC|}k^{a-3b}(\log k)^{1_{a=3b-1}} + 
\frac{2pL_{\ell}^2D_w}{m} k^{-2a}(\log k)^{1_{1=2a}}\Bigg).
\end{array}
\end{equation}

(ii) For sufficiently large $k$, the preceding bound is minimized at $a=\frac{2}{3}$, $b = \frac{1}{3}$, yielding
\begin{equation}
\begin{array}{ll}
&\Exp[\cL(\tilde{\beta}^k,\lambda^*)-\cL(\beta^*,\tilde{\lambda}^k)] \\
&\leq \Bigg( k^{-\frac{1}{3}}D + \left(\max(V_G^2,1)2m^{-1}pD +\frac{2p^2L_{\ell}^2V_G^4}{|\tilde{\cC}|}\right)k^{-\frac{1}{3}}  + \left(\frac{pL_{\ell}^2V_G^2}{m|\tilde{\cC}|}+\frac{2pL_{\ell}^2D_g^2}{m}\right)k^{-\frac{2}{3}}    \\   
&\quad + \left(\frac{p^2L_{\ell}^4V_G^4}{m^2|\tilde{\cC}|} + \frac{2p^2L_{\ell}^4V_G^4}{m^2|\tilde{\cC}|}\right)k^{-\frac{5}{3}}  + \frac{4pL_{\ell}^2U_G^2}{m|\cC|}k^{-\frac{4}{3}} + \frac{p L_\ell^2}{m} \left(\frac{2 U_G^2}{|\cC|}+ 2 D_g^2\right) k^{-1}   \\
&\quad + \frac{4mpL_\ell^2U_G^2}{|\cC|}k^{-\frac{1}{3}} + 
\frac{2pL_{\ell}^2D_w}{m} k^{-\frac{4}{3}}\Bigg),   \\
&= \mathcal{O}(k^{-\frac{1}{3}})
\end{array}
\end{equation}
where $D\equiv D_z+D_w$ is defined by \eqref{eq:saddbound} and \eqref{eq:w2}.
\end{theorem}
{\bf Proof}.
See Appendix~\ref{app: exprate} for the detailed proof.

\section{Numerical Experiments}\label{sec:experiment}

In this section, we evaluate the performance of the mini-batch stochastic projected compositional gradient descent ascent (MSPCG) algorithm for learning stochastic vector-valued functions under nonsmooth outer loss. Compared to previous studies, our experiments have solved the difficulties of compositional optimization with nonsmooth loss. All numerical experiments are conducted in MATLAB R2020a on a desktop equipped with an Inter(R) Core(TM) i7-10700F CPU @ 2.90GHz and 16GB of memory.

We focus on  the task of learning a vector-valued stochastic quadratic function under $\ell_1$-norm loss. The target stochastic vector-valued quadratic function is defined as
\begin{equation}\label{SSccm3}
F^\circ(x, \xi) = \frac{1}{2} {b}_0 \|x\|^2  + \xi \bar{B} x
\end{equation}
where ${b}_0 := (b_{0,1}, b_{0,2}, \dots, b_{0,q})^\top \in \mathbb{R}^q$, $ \bar{B} := ({b}_1^\top, {b}_2^\top, \dots, {b}_q^\top)^\top \in \mathbb{R}^{q \times n}$, $\bar{{b}}_i \in \mathbb{R}^n$, let $b = (b_0, \bar{B})$.
$\xi$ is a random variable with a real value. Let $\{x_1,\dots,x_p\}$ be a set of randomly generated trial points,  $\{\theta_1,\dots,\theta_m\}$ be a set of Gaussian distributions with $\theta_t \sim \mathcal{N}(\mu_t,\sigma_t)$ and $\mu_t=t-m/2, \sigma_t = t$. The distribution $\mathbb{P}_{\theta_t}$ of the observed variable $\xi_t$ is set as a degenerate distribution $\delta(\xi_t - \theta_t)$ centered on the parameter $\theta_t$, that is, $\Exp[\xi_t|\theta_t] = \theta_t$ and $Var(\xi_t| \theta_t) =0$, thus $\xi_t$ is equivalent to $\theta_t$. Then, for $j\in[p], t \in [m]$, we can compute
\begin{equation*}
\mathbb{E}_{\xi_t\sim\mathbb{P}_{\theta_t}}[F^\circ(x_j,\xi)]=  \frac{1}{2}b_0 \|x_j\|^2+(t-\frac{m}{2})\bar{B}x_j.
\end{equation*}
Then,
$
G(x,\beta;\xi)=\frac{1}{2} \beta_0 \|x\|^2+\xi\bar{\beta}x
$
with $\beta = [\beta_0, \bar{\beta}] \in \mathbb{R}^{q \times (1 + n)}$, $\beta_0 \in \mathbb{R}^q $ and $\bar{\beta} \in \mathbb{R}^{q \times n}$.  
We define a compact set
\begin{equation*}
\quad\mathcal{B} := \big\{ \beta = (\beta_0,\beta_1,\dots,\beta_n) : \|\beta_j\|_\infty \le 1 \;\; \forall j=0,\dots,n \big\}.
\end{equation*}

In the experiments, we set $n=10$, $p=500$, $m=20$, $q=3$ and run a maximum of 1500 iterations. Two step size parameters $\{\alpha_{k}=\alpha k^{-2/3}, \gamma_{k}= k^{-1/3}\}$, $\{\alpha_{k}=\alpha k^{-1/2}, \gamma_{k}= k^{-1/2}\}$ are tested, corresponding to the two-timescale and single-timescale, respectively. The learning rate $\alpha$ is tuned by grid search over $\{10^{-1},10^{-2},10^{-3},10^{-4},10^{-5}\}$. If the optimal value is located at the grid boundary, the search area is expanded to ensure that the final selection falls strictly inside. All experiments are repeated 10 times. 
\begin{figure}[tb]
\centering
\includegraphics[width=2.9in]{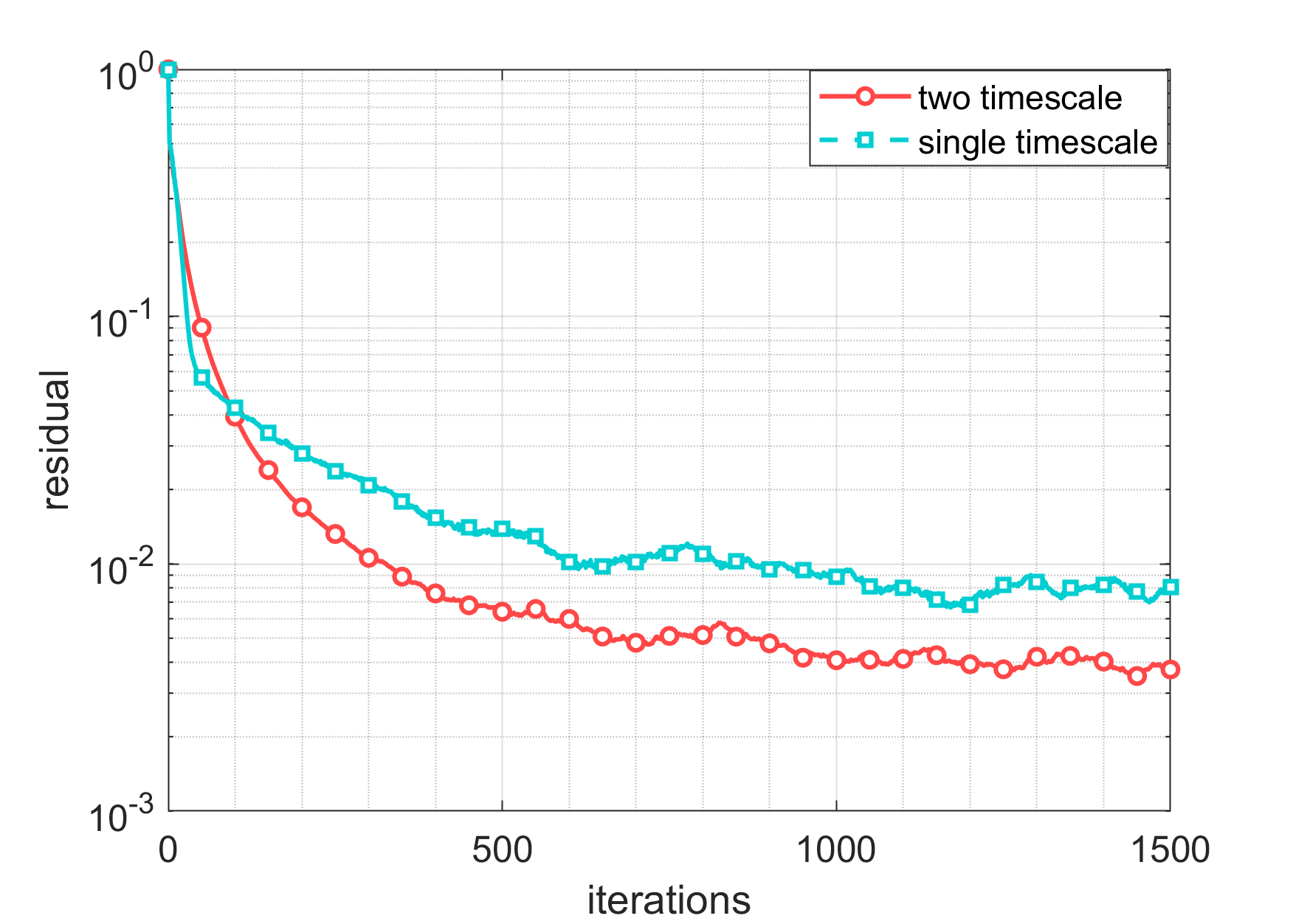}
\caption{Convergence of MSPCG with different timescale.}
\label{fig:f1}
\end{figure}

Figure~\ref{fig:f1} compares the two update schemes, using the relative residuals $\|\beta^k - b\| / \|b\|$ to evaluate the convergence of the proposed MSPCG algorithm. The two-timescale method achieves faster relative residual decay when updating the inner approximation $w$ and the variable $(\beta,\lambda)$ with different step sizes. In contrast, the single-timescale updates all variables with the same step size, showing more stable convergence and lower variance.
\begin{figure}[htbp]
\centering
\includegraphics[width=2.9in]{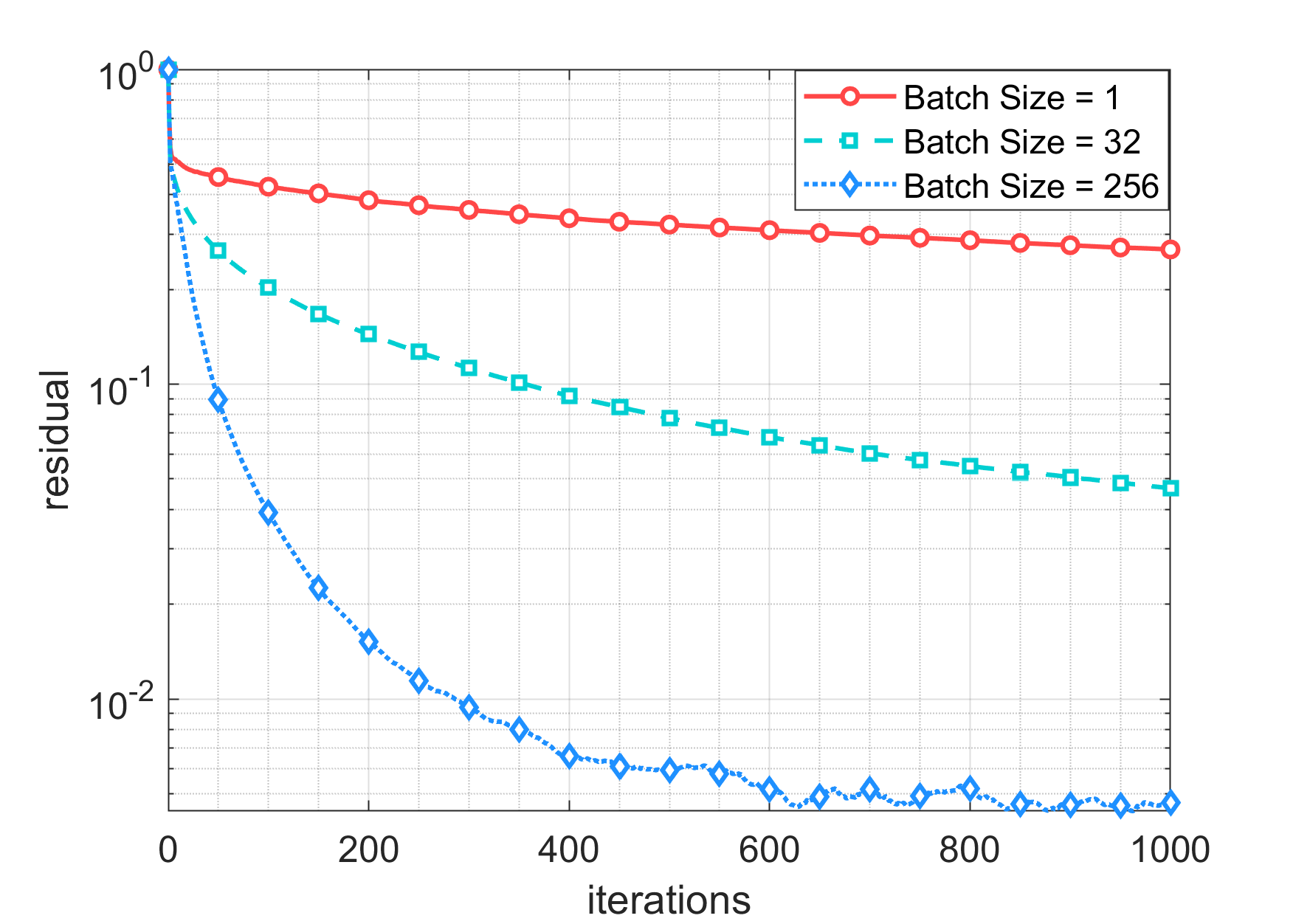}
\caption{Convergence of MSPCG with different batch sizes $|\cC|=|\cC_\nabla|\in\{1,32,256\}$.} 
\label{fig:f2}
\end{figure}

Figure \ref{fig:f2} shows the effect of batch size $|\cC|=|\cC_\nabla|\in\{1,32,256\}$. Larger batch sizes (e.g., $|\cC|=256$) result in smaller residuals and more stable convergence, while smaller batch sizes (e.g., $|\cC|=1$) lead to higher variance and unstable performance. This confirms the effectiveness of the mini-batch strategy in improving stability and accuracy. Finally, we compare two variants:
(i) the original SPCG, which does not include mini-batch and corrections for $w_{j,t}^{k+1}$, and (ii) our proposed MSPCG, which includes both mini-batch and correction updates.
\begin{figure}[htbp]
\centering
\includegraphics[width=2.9in]{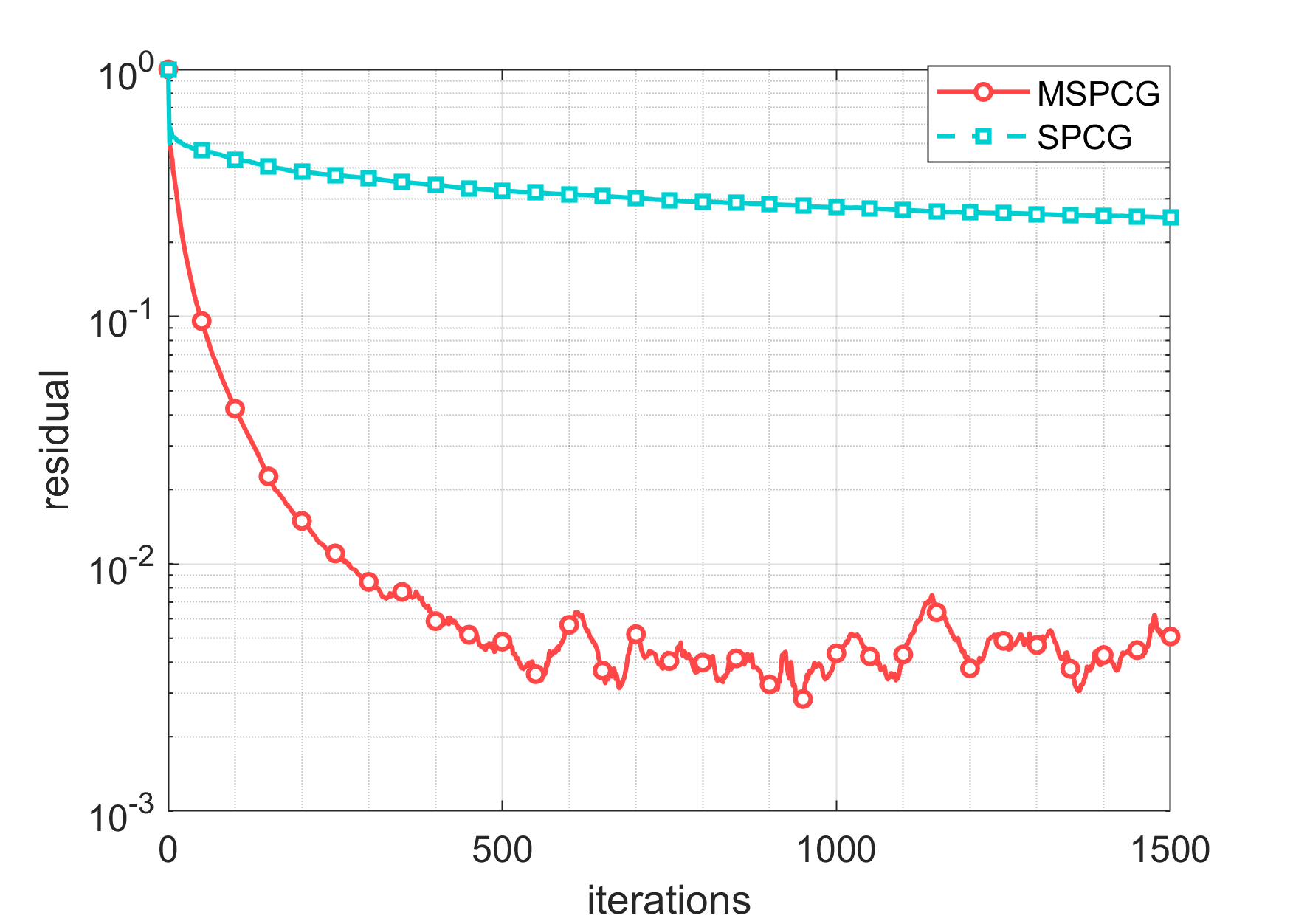}
\caption{Convergence comparison between MSPCG and SPCG.} 
\label{fig:f3}
\end{figure}

Figure~\ref{fig:f3} illustrates that the proposed MSPCG algorithm converges faster and is more stable, achieving a residual on the order of $10^{-3}$ within 1500 iterations, while the residual of SPCG without mini-batch  sampling is higher. These results confirm that combining mini-batch sampling with the correction and update of auxiliary approximation terms can effectively improve convergence performance and verify the theoretical analysis and practical application potential of MSPCG in solving nonsmooth stochastic compositional optimization problems.

\section{Conclusion}\label{sec:conclu}

In this paper, we studied stochastic vector-valued function learning ERM problem under nonsmooth loss and derived generalization bounds to characterize the performance of the ERM method. We proposed a mini-batch stochastic projected compositional gradient descent ascent (MSPCG) algorithm for solving the equivalent nonsmooth stochastic compositional minimax problem and established almost sure and expected convergence guarantees under mild assumptions. Numerical results are consistent with the theoretical analysis and demonstrate the practical effectiveness of MSPCG. Future work includes extending complexity guarantees to more general nonconvex settings and developing accelerated variants based on momentum or variance reduction techniques.

\bibliography{ref}

@article{essid2023implicit,
	title={An implicit gradient-descent procedure for minimax problems},
	author={Essid, Montacer and Tabak, Esteban G and Trigila, Giulio},
	journal={Mathematical Methods of Operations Research},
	volume={97},
	number={1},
	pages={57-89},
	year={2023},
	publisher={Springer}
}

@article{wang2017stochastic,
	title={Stochastic compositional gradient descent: algorithms for minimizing compositions of expected-value functions},
	author={Wang, Mengdi and Fang, Ethan X and Liu, Han},
	journal={Mathematical Programming},
	volume={161},
	pages={419-449},
	year={2017},
	publisher={Springer}
}

@article{chen2021solving,
  title={Solving stochastic compositional optimization is nearly as easy as solving stochastic optimization},
  author={Chen, Tianyi and Sun, Yuejiao and Yin, Wotao},
  journal={IEEE Transactions on Signal Processing},
  volume={69},
  pages={4937-4948},
  year={2021},
  publisher={IEEE}
}

@article{zhou2024near,
	title={Near-Optimal Distributed Minimax Optimization under the Second-Order Similarity},
	author={Zhou, Qihao and Ye, Haishan and Luo, Luo},
	journal={arXiv preprint arXiv:2405.16126},
	year={2024}
}

@article{hamedani2021primal,
	title={A primal-dual algorithm with line search for general convex-concave saddle point problems},
	author={Hamedani, Erfan Yazdandoost and Aybat, Necdet Serhat},
	journal={SIAM Journal on Optimization},
	volume={31},
	number={2},
	pages={1299-1329},
	year={2021},
	publisher={SIAM}
}

@article{luo2020stochastic,
	title={Stochastic recursive gradient descent ascent for stochastic nonconvex-strongly-concave minimax problems},
	author={Luo, Luo and Ye, Haishan and Huang, Zhichao and Zhang, Tong},
	journal={Advances in Neural Information Processing Systems},
	volume={33},
	pages={20566-20577},
	year={2020}
}

@article{boct2023alternating,
	title={Alternating proximal-gradient steps for (stochastic) nonconvex-concave minimax problems},
	author={Bo{\c{t}}, Radu Ioan and B{\"o}hm, Axel},
	journal={SIAM Journal on Optimization},
	volume={33},
	number={3},
	pages={1884--1913},
	year={2023},
	publisher={SIAM}
}

@article{baardman2023role,
	title={The role of optimization in some recent advances in data-driven decision-making},
	author={Baardman, Lennart and Cristian, Rares and Perakis, Georgia and Singhvi, Divya and Skali Lami, Omar and Thayaparan, Leann},
	journal={Mathematical Programming},
	volume={200},
	number={1},
	pages={1-35},
	year={2023},
	publisher={Springer}
}

@article{fairbrother2022problem,
	title={Problem-driven scenario generation: an analytical approach for stochastic programs with tail risk measure},
	author={Fairbrother, Jamie and Turner, Amanda and Wallace, Stein W},
	journal={Mathematical Programming},
	volume={191},
	number={1},
	pages={141-182},
	year={2022},
	publisher={Springer}
}

@article{hua2019gan,
	title={GAN-powered deep distributional reinforcement learning for resource management in network slicing},
	author={Hua, Yuxiu and Li, Rongpeng and Zhao, Zhifeng and Chen, Xianfu and Zhang, Honggang},
	journal={IEEE Journal on Selected Areas in Communications},
	volume={38},
	number={2},
	pages={334-349},
	year={2019},
	publisher={IEEE}
}

@book{shapiro2021lectures,
	title={Lectures on stochastic programming: modeling and theory},
	author={Shapiro, Alexander and Dentcheva, Darinka and Ruszczynski, Andrzej},
	year={2021},
	publisher={SIAM}
}

@article{shapiro1989asymptotic,
	title={Asymptotic properties of statistical estimators in stochastic programming},
	author={Shapiro, Alexander},
	journal={The Annals of Statistics},
	pages={841-858},
	year={1989},
	publisher={JSTOR}
}

@article{king1993asymptotic,
	title={Asymptotic theory for solutions in statistical estimation and stochastic programming},
	author={King, Alan J and Rockafellar, R Tyrrell},
	journal={Mathematics of Operations Research},
	volume={18},
	number={1},
	pages={148-162},
	year={1993},
	publisher={INFORMS}
}

@article{nemirovski2009robust,
	title={Robust stochastic approximation approach to stochastic programming},
	author={Nemirovski, Arkadi and Juditsky, Anatoli and Lan, Guanghui and Shapiro, Alexander},
	journal={SIAM Journal on optimization},
	volume={19},
	number={4},
	pages={1574-1609},
	year={2009},
	publisher={SIAM}
}

@article{vzavckova1966minimax,
	title={On minimax solutions of stochastic linear programming problems},
	author={{\v{Z}}{\'a}{\v{c}}kov{\'a}, Jitka},
	journal={{\v{C}}asopis pro p{\v{e}}stov{\'a}n{\'\i} matematiky},
	volume={91},
	number={4},
	pages={423-430},
	year={1966},
	publisher={Mathematical Institute of the Czechoslovak Academy of Sciences}
}

@article{shapiro2002minimax,
	title={Minimax analysis of stochastic problems},
	author={Shapiro, Alexander and Kleywegt, Anton},
	journal={Optimization Methods and Software},
	volume={17},
	number={3},
	pages={523-542},
	year={2002},
	publisher={Taylor \& Francis}
}

@article{bertsimas2010models,
	title={Models for minimax stochastic linear optimization problems with risk aversion},
	author={Bertsimas, Dimitris and Doan, Xuan Vinh and Natarajan, Karthik and Teo, Chung-Piaw},
	journal={Mathematics of Operations Research},
	volume={35},
	number={3},
	pages={580-602},
	year={2010},
	publisher={Informs}
}

@inproceedings{lin2020gradient,
	title={On gradient descent ascent for nonconvex-concave minimax problems},
	author={Lin, Tianyi and Jin, Chi and Jordan, Michael},
	booktitle={International conference on machine learning},
	pages={6083-6093},
	year={2020},
	organization={PMLR}
}

@book{rockafellar2009variational,
	title={Variational analysis},
	author={Rockafellar, R Tyrrell and Wets, Roger J-B},
	volume={317},
	year={2009},
	publisher={Springer Science \& Business Media}
}

@article{wu2024stochastic,
	title={Stochastic Functions Learning from Distribution-Driven Data: Generalization Bound and Algorithms},
	author={Wu, Jia and Xiao, Xian-Tao and Zhang, Li-Wei},
	journal={Journal of the Operations Research Society of China},
	pages={1-31},
	year={2024},
	publisher={Springer}
}

@incollection{robbins1971convergence,
	title={A convergence theorem for non negative almost supermartingales and some applications},
	author={Robbins, Herbert and Siegmund, David},
	booktitle={Optimizing methods in statistics},
	pages={233-257},
	year={1971},
	publisher={Elsevier}
}

@article{ban2019big,
	title={The big data newsvendor: Practical insights from machine learning},
	author={Ban, Gah-Yi and Rudin, Cynthia},
	journal={Operations Research},
	volume={67},
	number={1},
	pages={90-108},
	year={2019},
	publisher={INFORMS}
}

@article{zhang2023data,
	title={Data-driven piecewise affine decision rules for stochastic programming with covariate information},
	author={Zhang, Yiyang and Liu, Junyi and Zhao, Xiaobo},
	journal={arXiv preprint arXiv:2304.13646},
	year={2023}
}

@article{bertsimas2022data,
	title={Data-driven optimization: A reproducing kernel hilbert space approach},
	author={Bertsimas, Dimitris and Koduri, Nihal},
	journal={Operations Research},
	volume={70},
	number={1},
	pages={454-471},
	year={2022},
	publisher={INFORMS}
}

@book{lan2020first,
	title={First-order and stochastic optimization methods for machine learning},
	author={Lan, Guanghui},
	volume={1},
	year={2020},
	publisher={Springer}
}

@article{lan2012optimal,
	title={An optimal method for stochastic composite optimization},
	author={Lan, Guanghui},
	journal={Mathematical Programming},
	volume={133},
	number={1},
	pages={365-397},
	year={2012},
	publisher={Springer}
}

@book{rockafellar1997convex,
	title={Convex analysis},
	author={Rockafellar, R Tyrrell},
	volume={28},
	year={1997},
	publisher={Princeton university press}
}

@article{rudin1976principles,
  title={Principles of mathematical analysis},
  author={Rudin, Walter},
  journal={3rd ed},
  year={1976}
}

@book{vershynin2018high,
  title={High-dimensional probability: An introduction with applications in data science},
  author={Vershynin, Roman},
  volume={47},
  year={2018},
  publisher={Cambridge university press}
}

\newpage

\appendix
\section{Proofs for Section~\ref{sec:model}}
In this section, we present some proofs for technical lemmas in Section~\ref{sec:model}.	
\subsection{Proof of Lemma~\ref{lem:Lz} }\label{app:lemLz}
{\bf Proof}.
For $\forall F_1,F_2 \in {\cal H}$, define
$
\|{f_1}-{f_2}\|_{\infty} :=\sup_{(x,\theta) \in X \times \Theta}
\|\Exp_{\xi}[F_1(x;\xi)-F_2(x;\xi)]\|_{\infty}.
$ By Jensen's inequality,
\begin{equation*}
\begin{array}{ll}
\|{f_1}-{f_2}\|_{\infty}
&= \sup_{x\in X}\sup_{\theta\in \Theta}  \|\Exp_{\xi}[
F_1(x;\xi)]-\Exp_{\xi}[F_2(x;\xi)]\|_{\infty}    \\
&\leq\sup_{x\in X}\sup_{\xi\in\Xi}\|F_1(x;\xi)-F_2(x;\xi)\|_{\infty} \notag\\
&=\|F_1-F_2\|_{\infty},  
\end{array}
\end{equation*}
where the last equality implies the fact that $\|F_1-F_2\|_\infty:=\sup_{(x,\xi)\in X\times\Xi}\|F_1(x;\xi)-F_2(x;\xi)\|_{\infty}$.		
By rearranging the term, we obtain
$
|L_{\bz}(F_1) - L_{\bz}(F_2)| \leq |\mathcal{E}(F_1) - \mathcal{E}(F_2)| + |\mathcal{E}_{\bz}(F_1) - \mathcal{E}_{\bz}(F_2)|.
$
By the formulation \eqref{eq:ef} and Assumption \ref{assu:llip}, we have
\begin{equation*}
\begin{array}{ll}
|\mathcal{E}(F_1) - \mathcal{E}(F_2)| 
&= | \sup_{x \in X} \mathbb{E}_{\theta}[\ell(g(F_1,x,\theta))] - \sup_{x \in X} \mathbb{E}_{\theta} [\ell(g(F_2,x,\theta))] | \\
&\leq L_\ell \|F_1 - F_2\|_\infty.
\end{array}
\end{equation*}		
The analysis of $\mathcal{E}_{\bz}(F)$ in \eqref{meq:ezf} follows the same steps, we get
\begin{equation*}
\begin{array}{ll}
|\mathcal{E}_{\bz}(F_1) - \mathcal{E}_{\bz}(F_2)| 
&= | \max_{x \in X'} \frac{1}{m} \sum_{t=1}^m \ell(g(F_1,x,\theta_t)) - \max_{x \in X'} \frac{1}{m} \sum_{t=1}^m \ell(g(F_2,x,\theta_t)) |  \\
&\leq L_\ell \|F_1 - F_2\|_\infty.  
\end{array}
\end{equation*}
Combining both bounds, we have the desired result.

\subsection{Proof of Lemma \ref{lem:lzbound} }\label{app:lemlzbound}	
{\bf Proof}.
For the first inequality \eqref{eq:md1F1}, by the definition $\cE_{\bz}(F) = \max\limits_{x\in X'} \frac{1}{m} \sum_{t=1}^m \ell(g(F,x,\theta_t))\leq \sup\limits_{x\in X} \frac{1}{m} \sum_{t=1}^m \ell(g(F,x,\theta_t))
$ in \eqref{meq:ezf}, we have
\begin{equation*}
\begin{array}{ll}
-L_{\bz}(F)&=\cE_{\bz}(F)-\cE(F)  \\
&\leq \sup\limits_{x\in X}\frac{1}{m} \sum_{t=1}^m \ell(g(F,x,\theta_t))- \sup\limits_{x\in X} \Exp_{\theta \sim \bQ}[\ell(g(F,x,\theta))]  \\
&\leq\sup\limits_{x\in X}\left\{\frac{1}{m} \sum_{t=1}^m \ell(g(F,x,\theta_t))-\Exp_{\theta \sim \bQ}[\ell(g(F,x,\theta))]\right\}.
\end{array}
\end{equation*}

For the second inequality \eqref{eq:md1F2}, let $x^* = \arg\sup_{x \in X}\Exp_{\theta \sim \bQ}[\ell(g(F,x,\theta))]$ and $x_j$ be the closest point in the set $X'$ such that $\|x^* - x_j\| \leq \epsilon$. By Assumption \ref{assu:cover} and the Lipschitz continuity of $\ell$,
\begin{equation*}
\left| \ell(g(F,x^*,\theta)) - \ell(g(F,x_j,\theta)) \right| \leq L_\ell \|g(F,x^*,\theta) - g(F,x_j,\theta)\|_\infty \leq L_\ell \cdot 2\hat{\Delta}.
\end{equation*}
Taking supremum over $x$ and expectation over $\theta$, we have
$
\mathcal{E}(F) \leq \sup_{x \in X} \mathbb{E}_\theta[\ell(g(F,x,\theta))] + 2L_\ell \hat{\Delta}.
$
Combining with the definition of $\mathcal{E}_{\mathbf{z}}(F)$ yields \eqref{eq:md1F2}.	
The proof completes.

\subsection{Proof of Lemma \ref{lem:Hsubsetupbound} }\label{app:lemHsubsetupbound}	

{\bf Proof}.
For each subset, define the event $A_i:=\{\sup_{F\in H_i}|L_{\bz}(F)|\geq\epsilon\}$, $i\in[c]$. Since $\cH = \cup_{i=1}^c H_i$, it follows that
$
\left\{ \sup_{F \in \cH} |L_{\bz}(F)| \geq \epsilon \right\} = \cup_{i=1}^c A_i.
$
In other words, if there exists a function $F \in \cH$ such that $|L_{\bz}(F)| \geq \epsilon$, then $F$ must belong to at least one of the subsets $H_i$, and hence at least one $A_i$ occurs.

By the union bound lemma in \citep{vershynin2018high}, we have
$
\Pr\left[\cup_{i=1}^c A_i\right] \leq \sum_{i=1}^c \Pr[A_i].
$
Then, we can derive 
$
\Pr\left[\sup_{F \in \cH} |L_{\bz}(F)| \geq \epsilon\right] \leq \sum_{i=1}^c \Pr\left[\sup_{F \in H_i} |L_{\bz}(F)| \geq \epsilon\right].
$	

\subsection{Proof of Lemma \ref{lem:Hcoverupbound} }
\label{app:lemHcoverupbound}
{\bf Proof}.
For any \(F \in H_i\), the covering property implies that
$
\|F - F_i\|_\infty \leq \frac{\epsilon}{4L_\ell}.
$
Using the Lipschitz continuity of $L_\bz$ from Lemma \ref{lem:Lz}, we obtain
$
|L_\bz(F) - L_\bz(F_i)| \leq 2L_\ell\|F - F_i\|_\infty\leq 2L_\ell\cdot \frac{\epsilon}{4L_\ell} = \frac{\epsilon}{2}.
$
Thus, for any $F \in H_i$, we have
$
|L_\bz(F)| \leq |L_\bz(F_i)| + \frac{\epsilon}{2}.
$

Suppose that $\sup_{F \in H_i} |L_\bz(F)| \geq \epsilon$, then there exists \(F \in H_i\) such that $|L_\bz(F)| \geq \epsilon$. We have 
$
\epsilon \leq |L_\bz(F)| \leq |L_\bz(F_i)| + \frac{\epsilon}{2},
$
which implies
$
|L_\bz(F_i)| \geq \frac{\epsilon}{2}.
$
Thus, $\sup_{F \in H_i} |L_\bz(F)| \geq \epsilon$ implies that $|L_\bz(F_i)| \geq \epsilon/2$. Taking probability on both sides yields the desired bound
$
\Pr\left[\sup_{F \in H_i} |L_\bz(F)| \geq \epsilon \right] \leq \Pr\left[|L_\bz(F_i)| \geq \frac{\epsilon}{2}\right].
$

\section{Proofs for Section~\ref{sec:algoMSPCG}}
In this section, we provide   some detailed proofs for the convergence of MSPCG in Section~\ref{sec:algoMSPCG}.
\subsection{Proof of Lemma \ref{lem:bounds} }
\label{app:lembounds}
{\bf Proof}.
(i) Using the update rule \eqref{eq:wminicorr} and conditional expectation, we obtain  
\begin{equation*}
\begin{array}{ll}
&\Exp_k[\|w^{k+1}_{j,t}\|^2]\\
&\leq  (1-\gamma_k)\Exp_k\left[ (1+\gamma_k)\|w^{k}_{j,t}\|^2 + (1+\gamma_k^{-1})\left\|\bar{G}(x_j, \beta^k;\cC)-\bar{G}(x_j, \beta^{k-1};\cC)\right\|^2 \right] \\
& \quad +\gamma_k\left({2 U_G^2}/{|\cC|} + 2 D_g^2\right) \\
&\leq\displaystyle (1-\gamma_k^2)\|w^{k}_{j,t}\|^2 +\gamma_k^{-1}V_G^2\|\beta^k-\beta^{k-1}\|^2 + \gamma_k\left({2 U_G^2}/{|\cC|} + 2 D_g^2\right),
\end{array}
\end{equation*}
it follows that 
Young's inequality $\|a+b\|^2 \leq (1+\eta)\|a\|^2 + (1+\eta^{-1})\|b\|^2$ with $\eta = \gamma_k$, and $(1-\gamma_k)( 1+\gamma_k^{-1})=\gamma_k^{-1}(1-\gamma_k^2)\leq \gamma_k^{-1}$.

Combining with \eqref{eq:Lgrabeta} and \eqref{eq:beta}, by non-expansiveness we derive
\begin{equation}\label{eq:betak}
\begin{array}{ll}
\displaystyle\Exp_k[\|\beta^{k+1}-\beta^k\|^2] 
&\leq \frac{\alpha_k^2}{m^2}\sum_{j=1}^p\sum_{t=1}^m \Exp_k\left[\left\|\overline{\nabla_\beta G}(x_j, \beta^k;\tilde{\cC})\cdot \zeta^{k+1}_{j,t} \right\|^2\right]\\
&\leq  \frac{pL_{\ell}^2V_G^2}{m|\tilde{\cC}|}\alpha_k^2, 
\end{array}
\end{equation}
where 
the last inequality uses fact that $\Exp_k[\|\overline{\nabla_\beta G}(x_j, \beta^k;\tilde{\cC})\|^2]\leq V_G^2/|\tilde{\cC}|$ and $\|\zeta^{k+1}_{j,t}\|^2\leq L_\ell^2$. Similarly, combining with \eqref{eq:Lgralambda} and \eqref{eq:lambda}, we have
\allowdisplaybreaks
\begin{equation}\label{eq:lambdak}
\begin{array}{ll}
&\displaystyle \Exp_k[\|\lambda^{k+1}-\lambda^k\|^2]\\
&\leq
\frac{\alpha_k^2}{m^2}\sum_{j=1}^p\sum^m_{t=1}\Exp_k[\|\ell(w^{k+1}_{j,t})\|^2]\\
&\leq \frac{L_{\ell}^2\alpha_k^2(1-\gamma_k^2)}{m^2}\sum_{j=1}^p\sum^m_{t=1}\|w^{k}_{j,t}\|^2 +   \frac{p L_\ell^2V_G^2\alpha_k^2\gamma_k^{-1} }{m}\|\beta^k-\beta^{k-1}\|^2 + \frac{p L_\ell^2\alpha_k^2\gamma_k}{m}    \left(\frac{2 U_G^2}{|\cC|} + 2 D_g^2\right),
\end{array}
\end{equation}
where the first inequality uses the Cauchy-Schwarz inequality, and the last inequality follows that \eqref{eq:bound1} and $L_\ell$-Lipschitz continuity of $\ell$.		
This completes the proof of \eqref{eq:bound1}, \eqref{eq:boundbetak} and \eqref{eq:boundlambdak}.

(ii) Finally, if $\sum_{k=1}^{\infty}\alpha_{k-1}^2\gamma_k^{-1}<\infty$ holds, from \eqref{eq:boundbetak} one has
\begin{equation*}
\sum_{k=1}^{\infty}\gamma_k^{-1}\Exp_{k-1}[\|\beta^k-\beta^{k-1}\|^2]\leq\frac{pL_{\ell}^2V_G^2}{m|\tilde{\cC}|}\sum_{k=1}^{\infty}\alpha_{k-1}^2\gamma_k^{-1}<\infty,
\end{equation*}
and hence
$
\sum_{k=1}^{\infty}\gamma_k^{-1}\Exp\left[\|\beta^k-\beta^{k-1}\|^2\right]  <\infty.
$
By the monotone convergence theorem, we have that $\sum_{k=1}^T\gamma_k^{-1}\|\beta^k-\beta^{k-1}\|^2$ converges almost surely to a random variable with finite expectation as $T\rightarrow\infty$. Thus, the limit $\sum_{k=1}^{\infty}\gamma_k^{-1}\|\beta^k-\beta^{k-1}\|^2<\infty$ exists and is finite \emph{w.p.1}. The proof is completed.	

\subsection{Proof of Lemma \ref{lem:wk} }
\label{app:lemwk}
{\bf Proof}.
(i). From the update \eqref{eq:wminicorr}, we have
\begin{equation}\label{eq:updatew}		
\begin{array}{ll}
w^{k+1}_{j,t}-\left(G(x_j,\theta_t,\beta^{k}) - f^\circ(x_j,\theta_{t})\right)
=  (1-\gamma_k)a_k+(1-\gamma_k)b_k+\gamma_kc_k+(1-\gamma_k)d_k,
\end{array}		
\end{equation}		
where define 
$
a_k:=w^{k}_{j,t}-(G(x_j,\theta_t,\beta^{k-1}) - f^\circ(x_j,\theta_{t})),\, b_k:= G(x_j,\theta_t,\beta^{k-1})-G(x_j,\theta_t,\beta^{k}),\\ 
c_k:=\bar{G}(x_j, \beta^k;\cC)-G(x_j,\theta_t,\beta^{k}),\, d_k:=\bar{G}(x_j, \beta^{k};\cC)-\bar{G}(x_j, \beta^{k-1};\cC).
$			

Therefore, from \eqref{eq:updatew} one has
\begin{equation*}
(a_{k+1}-(1-\gamma_k)(b_{k}+d_{k}))^2 =((1-\gamma_k)a_k+\gamma_kc_{k})^2\leq (1-\gamma_k)^2a_k^2+\gamma_k^2c_{k}^2,
\end{equation*}
we obtain	
\begin{equation}\label{eq:ak1}
\begin{array}{ll}
(a_{k+1})^2&=\left(a_{k+1}-(1-\gamma_k)(b_{k}+d_{k})+(1-\gamma_k)(b_{k}+d_{k})\right)^2\\
&\leq(1-\gamma_k)a_k^2+2\gamma_k^2c_k^2+\gamma_k^{-1}(b_{k}+d_{k})^2.	
\end{array}
\end{equation}	
Taking expectation on both sides of \eqref{eq:ak1} conditioned on $\cF_k$, we have
\begin{equation*}
\begin{array}{ll}
&\Exp_k[\|w^{k+1}_{j,t}-(G(x_j,\theta_t,\beta^{k}) - f^\circ(x_j,\theta_{t}))\|^2] \\ 
&\leq  \Exp_k[(1-\gamma_k)a_k^2+2\gamma_k^2c_k^2+\gamma_k^{-1}(b_{k}+d_{k})^2]\\
&\overset{(1)}{=} (1-\gamma_k)\|a_k\|^2+2\gamma_k^2\Exp_k[\|c_k\|^2] +\gamma_k^{-1}\|b_k\|^2 + \gamma_k^{-1}\Exp_k[\|d_k\|^2]- 2\gamma_k^{-1}\|b_k\|^2 \\
&\overset{(2)}{\leq} (1-\gamma_k)\|w^{k}_{j,t}-(G(x_j,\theta_t,\beta^{k-1}) - f^\circ(x_j,\theta_{t}))\|^2 +2\gamma_k^2 U_G^2/|\cC| +\gamma_k^{-1}V_G^2\|\beta^{k}-\beta^{k-1}\|^2  \\
&\quad 
-\gamma_k^{-1} \|G(x_j,\theta_t,\beta^{k-1}) - G(x_j,\theta_t,\beta^{k})\|^2  \\
&\leq (1-\gamma_k)\|w^{k}_{j,t}-(G(x_j,\theta_t,\beta^{k-1}) - f^\circ(x_j,\theta_{t}))\|^2 +2\gamma_k^2 U_G^2/|\cC| +\gamma_k^{-1}V_G^2\|\beta^{k}-\beta^{k-1}\|^2,
\end{array}
\end{equation*}		
where the equality (i) is due to  $\mathbb{E}_k[d_k]=\mathbb{E}_k[\bar{G}(x_j, \beta^{k};\mathcal{C}) - \bar{G}(x_j, \beta^{k-1};\mathcal{C})]=G(x_j,\theta_t,\beta^{k}) - G(x_j,\theta_t,\beta^{k-1})=-b_k$, the inequality (ii) follows that $\Exp_{k}[\|\bar{G}(x_j, \beta^k;\cC) -G(x_j,\theta_t,\beta^{k})\|^2]\leq U_G^2/|\cC|$ and the bounded second moment of $G(x_j,\beta^{k},\xi_t)$ of Assumption~\ref{assumain} (ii), $\mathbb{E}_k[\|d_k\|^2]=\Exp_k[\|\bar{G}(x_j, \beta^{k};\cC)-\bar{G}(x_j, \beta^{k-1};\cC)\|^2]\leq V_G^2\|\beta^{k}-\beta^{k-1}\|^2$.

(ii). By (\ref{eq:boundbetak}) of Lemma~\ref{lem:bounds} and the recursive bound~\eqref{eq:w1}, we obtain
\begin{equation*}
\begin{array}{ll}
&\Exp[\|w_{j,t}^{k+1}-(G(x_j,\theta_t,\beta^{k}) - f^\circ(x_j,\theta_{t}))\|^2]\\ 
&= \Exp\left[\Exp_k[\|w^{k+1}_{j,t}-(G(x_j,\theta_t,\beta^{k}) - f^\circ(x_j,\theta_{t}))\|^2]\right]\\
&\leq  (1-\gamma_k)\Exp[\|w^{k}_{j,t}-(G(x_j,\theta_t,\beta^{k-1}) - f^\circ(x_j,\theta_{t}))\|^2]+\frac{pL_{\ell}^2V_G^4}{m|\tilde{\cC}|}\alpha_{k-1}^2\gamma_k^{-1}+\frac{2U_G^2}{|\cC|}\gamma_k^2\\
&\leq  \|(G(x_j,\theta_t,\beta^{0}) - f^\circ(x_j,\theta_{t}))-w^{1}_{j,t}\|^2+\frac{pL_{\ell}^2V_G^4}{m|\tilde{\cC}|}\sum_{k=1}^{\infty}\alpha_{k-1}^2\gamma_k^{-1}+\frac{2U_G^2}{|\cC|}\sum_{k=1}^{\infty}\gamma_k^2.  
\end{array} 
\end{equation*}
Define
\begin{equation*}
D_w:=\|(G(x_j,\theta_t,\beta^{0}) - f^\circ(x_j,\theta_{t}))-w^{1}_{j,t}\|^2+\frac{pL_{\ell}^2V_G^4}{m|\tilde{\cC}|}\sum_{k=1}^{\infty}\alpha_{k-1}^2\gamma_k^{-1}+\frac{2U_G^2}{|\cC|}\sum_{k=1}^{\infty}\gamma_k^2.
\end{equation*}
Therefore, if 
$
\sum_{k=1}^{\infty}\alpha_{k-1}^2\gamma_k^{-1}<\infty \, \text{and}\, \sum_{k=1}^{\infty}\gamma_k^{2}<\infty,
$
then $D_w< +\infty$ and the sequence is uniformly bounded. The proof is complete.

\subsection{Proof of Lemma \ref{lem:betak} }
\label{app:lembetak}
{\bf Proof}.
Recall that
$
\cL(\beta,\lambda)=  \sum_{j=1}^p \frac{\lambda_j}{m} \sum_{t=1}^m \ell\left(g_{j,t}(\beta)\right),
$
where $g_{j,t}(\beta):=\Exp_{\xi\sim \bP_{\theta_t}}[G(x_j,\beta;\xi)]-f^\circ(x_j,\theta_t)$, 
we have
\begin{equation*}
\begin{array}{ll}
\displaystyle\nabla_{\beta}\cL(\beta^k,\lambda^k)
&\displaystyle=\sum_{j=1}^p\frac{\lambda^k_j}{m} \sum_{t=1}^m\nabla_\beta g_{j,t}(\beta^k) \cdot\partial\ell(g_{j,t}(\beta^k))\\
&=\displaystyle\sum_{j=1}^p\frac{\lambda^k_j}{m} \sum_{t=1}^m\nabla_\beta G(x_j,\theta_t,\beta^k) \cdot\partial\ell\left(G(x_j,\theta_t,\beta^{k}) - f^\circ(x_j,\theta_{t})\right),
\end{array}
\end{equation*}
for any $\nu^k_{j,t}\in\partial\ell(G(x_j,\theta_t,\beta^{k}) - f^\circ(x_j,\theta_{t}))$. Let
\begin{equation*}
\Delta_k:=\sum_{j=1}^p 	\frac{\lambda^k_j}{m} \sum_{t=1}^m \nabla_\beta G(x_j,\theta_t,\beta^k) \cdot \left(\nu^k_{j,t}-\Exp_k[\zeta^{k+1}_{j,t}]\right).
\end{equation*}
For every $\beta\in\cB$, it follows from \eqref{eq:beta} and the non-expansiveness of projection $\Pi_{\cB}(\cdot)$ that
\begin{equation}\label{eq:betakk+1}
\begin{array}{ll}
\|\beta^{k+1}-\beta\|^2
&\leq \displaystyle
\left\|\beta^k-\beta-\alpha_k\sum_{j=1}^p\frac{\lambda_j^k}{m} \sum_{t=1}^m \overline{\nabla_\beta G}(x_j, \beta^k;\tilde{\cC})\cdot\zeta^{k+1}_{j,t}\right\|^2
\\
&=\displaystyle\|\beta^k-\beta\|^2-2 \alpha_k\left\langle\beta^k-\beta,\sum_{j=1}^p\frac{\lambda_j^k}{m} \sum_{t=1}^m \overline{\nabla_\beta G}(x_j, \beta^k;\tilde{\cC})\cdot \zeta^{k+1}_{j,t}\right\rangle\\[6pt]
&\displaystyle\quad +\alpha_k^2\left\|\sum_{j=1}^p\frac{\lambda_j^k}{m} \sum_{t=1}^m \overline{\nabla_\beta G}(x_j, \beta^k;\tilde{\cC})\cdot \zeta^{k+1}_{j,t}\right\|^2.
\end{array}
\end{equation}
Taking expectation conditioning on $\cF_k$ on both sides of \eqref{eq:betakk+1}, we have
\begin{equation}\label{eq:betak2}
\begin{array}{ll}
&\Exp_k[\|\beta^{k+1}-\beta\|^2]\\
&\leq \displaystyle\|\beta^k-\beta\|^2-2\alpha_k(\beta^k-\beta)^{T}\Exp_k\left[\sum_{j=1}^p\frac{\lambda_j^k}{m} \sum_{t=1}^m \overline{\nabla_\beta G}(x_j, \beta^k;\tilde{\cC})\cdot\zeta^{k+1}_{j,t}\right]+\frac{pL_{\ell}^2V_G^2}{m|\tilde{\cC}|}\alpha_k^2\\
&= \displaystyle\|\beta^k-\beta\|^2-2\alpha_k(\beta^k-\beta)^\top\nabla_{\beta}  \cL(\beta^k,\lambda^k)+2\alpha_k(\beta^k-\beta)^\top \Delta_k+\frac{pL_{\ell}^2V_G^2}{m|\tilde{\cC}|}\alpha_k^2,
\end{array}
\end{equation}
where the first inequality follows from \eqref{eq:betak} and the last equality follows the fact that $\Exp_k[\overline{\nabla_\beta G}(x_j, \beta^k;\tilde{\cC})]=\nabla_\beta G(x_j,\theta_t,\beta^k)$ and
\begin{equation}\label{eq:betak1}
\begin{array}{ll}
\displaystyle\Exp_k\left[\sum_{j=1}^p \frac{\lambda_j^k}{m} \sum_{t=1}^m \overline{\nabla_\beta G}(x_j, \beta^k;\tilde{\cC})\cdot\zeta^{k+1}_{j,t}\right] 
&= \displaystyle\sum_{j=1}^p\frac{\lambda_j^k}{m} \sum_{t=1}^m\nabla_\beta G(x_j,\theta_t,\beta^k)\Exp_k[\zeta^{k+1}_{j,t}]  \\[8pt]
&= \nabla_{\beta}  \cL(\beta^k,\lambda^k)-\Delta_k.
\end{array}
\end{equation}
For the third term of \eqref{eq:betak2}, in view of the definition of $\Delta_k$, one has
\begin{equation}
\begin{array}{ll}
&2\alpha_k(\beta^k-\beta)^\top\Delta_k  \\
&\leq \displaystyle\frac{\gamma_kL_{\ell}^2}{2}\sum_{j=1}^p\sum_{t=1}^m\Exp_k[\|G(x_j,\theta_t,\beta^{k}) - f^\circ(x_j,\theta_{t})-w^{k+1}_{j,t}\|^2]+2m^{-1}pV_G^2\alpha_k^2\gamma_k^{-1}\|\beta^k-\beta\|^2,
\end{array}
\end{equation}
where the first inequality is due to $2ab\leq \gamma_{k}a^2+\gamma_{k}^{-1}b^2$, the second inequality is by $(\lambda^k_j)^2\leq 1$, the Lipschitz continuity of the outer loss function $\ell$ and its subdifferential, and $\|\nabla_\beta G(x_j,\theta_t,\beta^k)\|^2\leq V_G^2$. The conclusion is derived by substituting this into \eqref{eq:betak2}.

\subsection{Proof of Lemma \ref{lem:lambdak} }
\label{app:lemlambdak}
{\bf Proof}.
The proof idea is similar to Lemma $\ref{lem:betak}$. It follows  from \eqref{eq:Lgralambda} that for any $\lambda\in\Lambda$,	
\begin{equation}\label{eq:lambdak1}
\begin{array}{ll}
&\Exp_k[\| \lambda^{k+1}-\lambda\|^2]\\
&\leq  \Exp_k\left[\left\|\lambda^{k}-\lambda+\frac{\alpha_k}{m}\hat{w}^{k+1}\right\|^2\right]\\
&\leq \|\lambda^{k}-\lambda\|^2+\frac{\alpha_k^2}{m^2} \Exp_k[\|\hat{w}^{k+1}\|^2] + \frac{2\alpha_k}{m}(\lambda^k-\lambda)^\top \Exp_k[\hat{w}^{k+1}]\\
&\leq\|\lambda^{k}-\lambda\|^2+\frac{L_{\ell}^2\alpha_k^2(1-\gamma_k^2)}{m^2}\sum_{j=1}^p\sum^m_{t=1}\|w^{k}_{j,t}\|^2 +   \frac{p L_\ell^2V_G^2\alpha_k^2\gamma_k^{-1} }{m}\|\beta^k-\beta^{k-1}\|^2 \\
&\quad + \frac{p L_\ell^2\alpha_k^2\gamma_k}{m}    (\frac{2 U_G^2}{|\cC|} + 2 D_g^2) + 2\alpha_k(\cL(\beta^k,\lambda^k)-\cL(\beta^k,\lambda)) \\ 
&\quad +\frac{2\alpha_k}{m}(\lambda^k-\lambda)^\top \Exp_k\left[\hat{w}^{k+1}-\sum_{j=1}^p\sum_{t=1}^m{\ell(g_{j,t}(\beta^k))}\right],
\end{array}
\end{equation}
where the first inequality uses the non-expansiveness of projection $\Pi_{\Lambda}$, the last inequality dues to \eqref{eq:lambdak} and $\cL(\beta^k,\lambda):=\sum_{j=1}^p\frac{\lambda_j}{m}\sum_{t=1}^m{\ell(g_{j,t}(\beta^k))}=\frac{1}{m}\lambda^\top\sum_{j=1}^p\sum_{t=1}^m{\ell(g_{j,t}(\beta^k))}$. Then, it is sufficient to derive the bound of the last term of \eqref{eq:lambdak1}.
Observing that
\begin{equation*}
\begin{array}{ll}   
&\Exp_k\left[\hat{w}_j^{k+1}-\sum_{t=1}^m{\ell(g_{j,t}(\beta^k))}\right]        =\sum_{t=1}^m\Exp_k[\ell(w^{k+1}_{j,t})-\ell(g_{j,t}(\beta^k))]
,\end{array}
\end{equation*}
we have
\allowdisplaybreaks
\begin{equation}
\begin{array}{ll}  
&\frac{2\alpha_k}{m}(\lambda^k-\lambda)^\top 	\Exp_k\left[\hat{w}^{k+1}-\sum_{j=1}^p\sum_{t=1}^m{\ell(g_{j,t}(\beta^k))}\right]  \\
=& \sum_{j=1}^p\sum_{t=1}^m\frac{2\alpha_k}{m}(\lambda^k_j-\lambda_j)\cdot \Exp_k[\ell(w^{k+1}_{j,t})-\ell(g_{j,t}(\beta^k))]   \\
\leq& \frac{\gamma_kL_{\ell}^2}{2}\sum_{j=1}^p\sum_{t=1}^m\Exp_k[\|w^{k+1}_{j,t}-(G(x_j,\theta_t,\beta^{k}) - f^\circ(x_j,\theta_{t}))\|^2]+\frac{2\alpha_k^2 p}{\gamma_k m}\|\lambda^k-\lambda\|^2,    
\end{array}
\end{equation}
it follows the fact that $2ab\leq \gamma_k a^2+\gamma_k^{-1}b^2$. Plugging the above inequality into \eqref{eq:lambdak1}, we derive the claimed results.

\subsection{Proof of Lemma \ref{lem:opso} }
\label{app:lemopso}
{\bf Proof}.
From ($\ref{eq:saddle}$), assume that $\cL(\beta,\lambda)$ is convex w.r.t $\beta$ for any $(\beta^*,\lambda^*)\in Z^*$, it holds that 
\begin{equation}\label{eq:convbeta}
\begin{array}{ll}
&-2\alpha_k(\beta^k-\beta^*)^\top\nabla_{\beta}  \cL(\beta^k,\lambda^k)+2\alpha_k(\cL(\beta^k,\lambda^k)-\cL(\beta^k,\lambda^*))\\
&\leq -2\alpha_k(\cL(\beta^k,\lambda^*)-\cL(\beta^*,\lambda^k)).
\end{array}
\end{equation}
From Lemma \ref{lem:betak} (taking $\beta=\beta^*$) and Lemma \ref{lem:lambdak} (taking $\lambda=\lambda^*$), we have
\begin{equation*}
\begin{array}{ll}
&\Exp_k[\|(\beta^{k+1},\lambda^{k+1})-(\beta^*,\lambda^*)\|^2] \\
&\leq (1+\max(V_G^2,1)2m^{-1}p\alpha_k^2\gamma_k^{-1})\|(\beta^{k},\lambda^{k})-(\beta^*,\lambda^*)\|^2 \\
&\quad-  2\alpha_k(\cL(\beta^k,\lambda^*)-\cL(\beta^*,\lambda^k))+\gamma_kL_{\ell}^2\sum_{j=1}^p\sum_{t=1}^m \Exp_k[\|w^{k+1}_{j,t}-(G(x_j,\theta_t,\beta^{k}) - f^\circ(x_j,\theta_{t}))\|^2]\\
&\quad+ \frac{pL_{\ell}^2V_G^2}{m|\tilde{\cC}|}\alpha_k^2+ \frac{L_{\ell}^2\alpha_k^2(1-\gamma_k^2)}{m^2}\sum_{j=1}^p\sum^m_{t=1}\|w^{k}_{j,t}\|^2 +   \frac{p L_\ell^2V_G^2\alpha_k^2\gamma_k^{-1} }{m}\|\beta^k-\beta^{k-1}\|^2 \\
&\quad + \frac{p L_\ell^2\alpha_k^2\gamma_k}{m}    \left(\frac{2 U_G^2}{|\cC|} + 2 D_g^2\right).	
\end{array}	
\end{equation*}
Rearranging constants gives the results.

\subsection{Coupled supermartingale convergence lemma}
\label{app:lemCSCL}
\begin{lemma}\label{lem:CSCL}
Let $\{\xi^k\}$, $\{\zeta^k\}$, $\{u^k\}$, $\{\bar u^k\}$, $\{\eta^k\}$,
$\{\theta^k\}$, $\{\epsilon^k\}$, $\{\mu^k\}$ and $\{\nu^k\}$ be sequences of nonnegative random variables such that
\begin{equation}
\begin{array}{ll}
\Exp[\xi^{k+1}|{\cal G}^k]\leq(1+\eta^k)\xi^k-u^k+c\theta^k\zeta^k+\mu^k,\\[6pt]
\Exp[\zeta^{k+1}|{\cal G}_k]\leq(1-\theta^k) \zeta^k-\bar u^k+\epsilon^k \xi^k+\nu^k,
\end{array}		
\end{equation}
where ${\cal G}^k$ denotes the filtration generated by the collection $\{(\xi^j,\zeta^j,u^j,\bar{u}^j,\eta^j,\theta^j,\epsilon^j,\mu^j,\nu^j)\}_{j=0}^k$,  and $c$ is a positive scalar. Also assume that
\begin{equation}
\sum_{k=0}^{\infty} \eta^k <\infty,\quad\sum_{k=0}^{\infty}\epsilon^k <\infty,\quad
\sum_{k=0}^{\infty} \mu^k <\infty,\quad\sum_{k=0}^{\infty}\nu^k <\infty,
\end{equation}
\emph{w.p.1}.
Then $\xi^k$ and $\zeta^k$ converge \emph{a.s} to two nonnegative random variables, respectively, and it holds \emph{w.p.1} that
$
\sum_{k=0}^{\infty} u^k < \infty,\, \sum_{k=0}^{\infty} \bar u^k <\infty,\,
\sum_{k=0}^{\infty} \theta^k\zeta^k <\infty.
$
\end{lemma}	

\subsection{Proof of Theorem \ref{th:as} }
\label{app:thas}
{\bf Proof}.
Taking the sum of both sides of Lemma \ref{lem:wk} (i), we obtain	
\begin{equation}\label{eq:ast1}
\begin{array}{ll}
& \Exp_k\left[\sum_{j=1}^p\sum_{t=1}^m\left\|w^{k+1}_{j,t}-(G(x_j,\theta_t,\beta^{k}) - f^\circ(x_j,\theta_{t}))\right\|^2\right] \\
&\leq  (1-\gamma_k)\sum_{j=1}^p\sum_{t=1}^m\left\|w^{k}_{j,t}-(G(x_j,\theta_t,\beta^{k-1}) - f^\circ(x_j,\theta_{t}))\right\|^2+mp\gamma_k^{-1}V_G^2\|\beta^k-\beta^{k-1}\|^2 \\
&\quad +2mp\gamma_k^2U_G^2/|\cC|.
\end{array}
\end{equation}	
By Lemma \ref{lem:bounds} (ii), we have     $\sum_{k=1}^{\infty}\gamma_k^{-1}\|\beta^k-\beta^{k-1}\|^2<\infty, \emph{w.p.1.}
$

Combining with     $\sum_{k=0}^{\infty}\left(\alpha_k^2+\gamma_k^2+\frac{\alpha_k^2}{\gamma_{k}}\right)<\infty
$
and $\cL(\beta^*,\lambda^k)-\cL(\beta^k,\lambda^*)\leq 0$, it suggests that the supermartingale convergence Lemma \ref{lem:CSCL} applies to \eqref{eq:w1} in Lemma \ref{lem:wk} (i) and \eqref{lem:saddle} in Lemma \ref{lem:opso}, we have		
\begin{equation}\label{eq:ast2}
\begin{array}{ll}
&\Exp_k[\|(\beta^{k+1},\lambda^{k+1})-(\beta^*,\lambda^*)\|^2] \\
&\leq (1+\max(V_G^2,1)2m^{-1}p\alpha_k^2\gamma_k^{-1})\|(\beta^{k},\lambda^{k})-(\beta^*,\lambda^*)\|^2  \\
&\quad- 2\alpha_k(\cL(\beta^k,\lambda^*)-\cL(\beta^*,\lambda^k)) +\gamma_kL_{\ell}^2\sum_{j=1}^p\sum_{t=1}^m \Exp_k[\|w^{k+1}_{j,t}-(G(x_j,\theta_t,\beta^{k}) - f^\circ(x_j,\theta_{t}))\|^2]\\
&\quad+ \frac{pL_{\ell}^2V_G^2}{m|\tilde{\cC}|}\alpha_k^2+ \frac{L_{\ell}^2\alpha_k^2(1-\gamma_k^2)}{m^2}\sum_{j=1}^p\sum^m_{t=1}\|w^{k}_{j,t}\|^2 +   \frac{p L_\ell^2V_G^2\alpha_k^2\gamma_k^{-1} }{m}\|\beta^k-\beta^{k-1}\|^2   \\
&\quad+ \frac{p L_\ell^2\alpha_k^2\gamma_k}{m}    \left(\frac{2 U_G^2}{|\cC|} + 2 D_g^2\right) \\	
&\leq (1+\max(V_G^2,1)2m^{-1}p\alpha_k^2\gamma_k^{-1})\|(\beta^{k},\lambda^{k})-(\beta^*,\lambda^*)\|^2 \\
&\quad- 2\alpha_k(\cL(\beta^k,\lambda^*)-\cL(\beta^*,\lambda^k))+\gamma_kL_{\ell}^2\sum_{j=1}^p\sum_{t=1}^m\|w^k_{j,t}-(G(x_j,\theta_t,\beta^{k-1}) - f^\circ(x_j,\theta_{t}))\|^2\\
&\quad + mpL_{\ell}^2V_G^2\|\beta^k-\beta^{k-1}\|^2 +2mp\gamma_k^3L_{\ell}^2U_G^2/|\cC|\\ 
&\quad+ \frac{pL_{\ell}^2V_G^2}{m|\tilde{\cC}|}\alpha_k^2+ \frac{L_{\ell}^2\alpha_k^2(1-\gamma_k^2)}{m^2}\sum_{j=1}^p\sum^m_{t=1}\|w^{k}_{j,t}\|^2 +   \frac{p L_\ell^2V_G^2\alpha_k^2\gamma_k^{-1} }{m}\|\beta^k-\beta^{k-1}\|^2  \\
&\quad  + \frac{p L_\ell^2\alpha_k^2\gamma_k}{m}    \left(\frac{2 U_G^2}{|\cC|} + 2 D_g^2\right).     
\end{array}
\end{equation}
Take any $(\beta^*,\lambda^*)\in Z^*$, we can apply Lemma \ref{lem:CSCL} to \eqref{eq:ast1} and \eqref{eq:ast2} with 
\begin{equation}
\begin{array}{ll}
\xi^k=\|(\beta^{k},\lambda^{k})-(\beta^*,\lambda^*)\|^2,\ \zeta^k= \sum_{j=1}^p \sum_{t=1}^m \|w^{k}_{j,t}-(G(x_j,\theta_t,\beta^{k-1}) - f^\circ(x_j,\theta_{t}))\|^2, \\ 
u^k=2\alpha_k(\cL(\beta^k,\lambda^*)-\cL(\beta^*,\lambda^k)),\ \bar{u}^k=0,\ \eta^k=\max(V_G^2,1)2m^{-1}p\alpha_k^2\gamma_k^{-1},\\
\theta^k=\gamma_k,\ \epsilon_k=0,\\ 
\mu^k= mpL_{\ell}^2V_G^2\|\beta^k-\beta^{k-1}\|^2+2mp\gamma_k^3L_{\ell}^2U_G^2/|\cC|\\ 
\quad\quad\quad + \frac{pL_{\ell}^2V_G^2}{m|\tilde{\cC}|}\alpha_k^2+ \frac{L_{\ell}^2\alpha_k^2(1-\gamma_k^2)}{m^2}\sum_{j=1}^p\sum^m_{t=1}\|w^{k}_{j,t}\|^2 +   \frac{p L_\ell^2V_G^2\alpha_k^2\gamma_k^{-1} }{m}\|\beta^k-\beta^{k-1}\|^2 \\
\quad\quad\quad + \frac{p L_\ell^2\alpha_k^2\gamma_k}{m}    \left(\frac{2 U_G^2}{|\cC|} + 2 D_g^2\right),   \\ \nu^k=mp\gamma_k^{-1}V_G^2\|\beta^k-\beta^{k-1}\|^2+2mp\gamma_k^2U_G^2/|\cC|,\,c=L_{\ell}^2.
\end{array}
\end{equation}
Therefore, we conclude that both the sequence  $\|(\beta^{k},\lambda^{k})-(\beta^*,\lambda^*)\|^2$ and the recursive error term $\sum_{j=1}^p\sum_{t=1}^m\|w^{k}_{j,t}-(G(x_j,\theta_t,\beta^{k-1}) - f^\circ(x_j,\theta_{t}))\|^2$ converge \emph{a.s} to two finite random variables. 
Moreover, we have
\begin{equation*}
\begin{array}{cc}
\sum_{k=1}^{\infty} \alpha_k(\cL(\beta^k,\lambda^*)-\cL(\beta^*,\lambda^k)) <\infty, \; \emph{a.s}.  \\
\sum_{k=1}^{\infty}\left\{\gamma_k\sum_{j=1}^p\sum_{t=1}^m\|w^{k}_{j,t}-(G(x_j,\theta_t,\beta^{k-1}) - f^\circ(x_j,\theta_{t}))\|^2\right\}<\infty,\; \emph{a.s}. 
\end{array}
\end{equation*}
Since $\sum_{k=0}^{\infty}\alpha_k=\infty$, $\sum_{k=0}^{\infty}\gamma_k=\infty$, we derive that
$
\liminf\limits_{k\rightarrow\infty} (\cL(\beta^k,\lambda^*)-\cL(\beta^*,\lambda^k))=0$,	$\liminf\limits_{k\rightarrow\infty} \sum_{j=1}^p\sum_{t=1}^m\|w^{k}_{j,t}-(G(x_j,\theta_t,\beta^{k-1}) - f^\circ(x_j,\theta_{t}))\|^2=0, \; \emph{a.s}. 
$
Combined with almost sure convergence of $\sum_{j=1}^p\sum_{t=1}^m\|w^{k}_{j,t}-(G(x_j,\theta_t,\beta^{k-1}) - f^\circ(x_j,\theta_{t}))\|^2$, $\forall j\in[p], t\in[m]$, we deduce that 
$
w^{k}_{j,t}-(G(x_j,\theta_t,\beta^{k-1}) - f^\circ(x_j,\theta_{t}))\to 0 \; \emph{a.s}.
$

Furthermore, by Lemma~\ref{lem:CSCL}, the sequence $\left\{ \|(\beta^k, \lambda^k) - (\beta^*, \lambda^*)\|^2 \right\}$ converges \emph{a.s} to a nonnegative random variable. Under the convex-concave structure of the composite function $\mathcal{L}(\beta, \lambda)$, and compact convex set $\cB,\Lambda$, the saddle point set $Z^*$ is guaranteed to be closed and convex \citep{rockafellar1997convex}, and then the convergence of the distance $\|(\beta^k, \lambda^k) - z^*\|^2$ for any $z^* \in Z^*$ implies that $\{(\beta^k, \lambda^k)\}$ is bounded \emph{a.s}.	Moreover, from $\sum_{k=1}^\infty \alpha_k (\mathcal{L}(\beta^k, \lambda^*) - \mathcal{L}(\beta^*, \lambda^k)) < \infty$ and $\sum_{k=0}^{\infty}\alpha_k=\infty$, it follows that
$
\liminf\limits_{k\rightarrow\infty} \cL(\beta^k,\lambda^*)=\cL(\beta^*,\lambda^k) \; \emph{a.s}, 
$
and there exists a subsequence \(\{k_j\}\) satisfying 
$
\lim_{j\to\infty} ( \mathcal{L}(\beta^{k_j},\lambda^{*}) - \mathcal{L}(\beta^{*},\lambda^{k_j}) ) = 0 \; \emph{a.s}.
$ 
Due to the boundedness, this subsequence has a limit point \((\bar{\beta},\bar{\lambda})\) which must be a saddle point. Finally, since \(\|(\beta^{k},\lambda^{k})-z^{*}\|^{2}\) converges \emph{a.s} for any fixed \(z^{*}\in Z^{*}\) and \(Z^{*}\) is closed and convex, the sequence \(\{(\beta^{k},\lambda^{k})\}\) must converge \emph{a.s} to a single saddle point in $z^* \in Z^*$. 
%

\subsection{Proof of Theorem \ref{theo:rate1} }
\label{app: exprate}
{\bf Proof}.
(i). By Assumption~\ref{assumain} (iii) and the triangle inequality, we have
\begin{equation*}
\|w^{k}_{j,t}\|^2\leq 2\|w^{k}_{j,t}-(G(x_j,\theta_t,\beta^{k-1}) - f^\circ(x_j,\theta_{t}))\|^2+2D_g^2,
\end{equation*}
and summing over $j,t$ gives
\begin{equation*}
\sum_{j=1}^p\sum_{t=1}^m\|w^{k}_{j,t}\|^2\leq 2\sum_{j=1}^p\sum_{t=1}^m\|w^{k}_{j,t}-(G(x_j,\theta_t,\beta^{k-1}) - f^\circ(x_j,\theta_{t}))\|^2+2mpD_g^2.
\end{equation*}
Define the random variable
\begin{equation*}
\begin{array}{ll}
J^k &:= \|\beta^k-\beta^*\|^2+\|\lambda^k-\lambda^*\|^2+ (\gamma_{k}^2L_\ell^2) \sum_{j=1}^p\sum_{t=1}^m\|w^{k}_{j,t}-(G(x_j,\theta_t,\beta^{k-1}) - f^\circ(x_j,\theta_{t}))\|^2   \notag\\
&=a_{k} + (\gamma_{k}^2 L_\ell^2) b_{k},  \notag		
\end{array}
\end{equation*}
so we have $\Exp[J^k]\leq D_z+L_\ell^2mpD_w\equiv D$ for all $k$.
We multiply \eqref{eq:ast1} by $\gamma_{k}L_\ell^2(1+\gamma_{k})$ yields
and take its sum with \eqref{lem:saddle}, and we obtain
\begin{equation}
\begin{array}{ll} \label{eq:Jeq1}
&\Exp_k[J^{k+1}]  \\
=& \Exp_k[a_{k+1}]+ (\gamma_{k}^2 L_\ell^2) \Exp_k[b_{k+1}] \\
\leq& (1+\max(V_G^2,1)2m^{-1}p\alpha_k^2\gamma_k^{-1})a_{k} -2\alpha_k(\cL(\beta^k,\lambda^*)-\cL(\beta^*,\lambda^k))  + \frac{p L_{\ell}^2V_G^2}{m|\tilde{\cC}|}\alpha_k^2    \\
& + \frac{L_{\ell}^2\alpha_k^2(1-\gamma_k^2)}{m^2}\sum_{j=1}^p\sum^m_{t=1}\|w^{k}_{j,t}\|^2 +   \left(\frac{p L_\ell^2V_G^2\alpha_k^2\gamma_k^{-1} }{m} +mpL_\ell^2(1+\gamma_{k})V_G^2 \right) \|\beta^k-\beta^{k-1}\|^2  \\
& + \frac{p L_\ell^2\alpha_k^2\gamma_k}{m}    \left(\frac{2 U_G^2}{|\cC|} + 2 D_g^2\right) +\gamma_{k}L_\ell^2(1-\gamma_k^2)b_k +2 m p\gamma_k^3(1+\gamma_{k})L_\ell^2 U_G^2/|\cC|  \\  
\leq& (1+\max(V_G^2,1)2m^{-1}p\alpha_k^2\gamma_k^{-1}) J^k - 2\alpha_k(\cL(\beta^k,\lambda^*)-\cL(\beta^*,\lambda^k))+\frac{p L_{\ell}^2 V_G^2}{m|\tilde{\cC}|}\alpha_k^2   \\
& + \frac{L_{\ell}^2\alpha_k^2(1-\gamma_k^2)}{m^2}\sum_{j=1}^p\sum^m_{t=1}\|w^{k}_{j,t}\|^2  + \frac{p L_\ell^2\alpha_k^2\gamma_k}{m} \left(\frac{2 U_G^2}{|\cC|} + 2 D_g^2\right)   \\
& + \left(\frac{p L_\ell^2V_G^2\alpha_k^2\gamma_k^{-1} }{m}+mp\gamma_k^{-1}(1+\gamma_k)V_G^2\right)\|\beta^k-\beta^{k-1}\|^2 +2mp\gamma_k^3(1+\gamma_{k})L_\ell^2U_G^2/|\cC|    \\
\leq& (1+\max(V_G^2,1)2m^{-1}p\alpha_k^2\gamma_k^{-1}) J^k - 2\alpha_k(\cL(\beta^k,\lambda^*)-\cL(\beta^*,\lambda^k))+\frac{p L_{\ell}^2 V_G^2}{m|\tilde{\cC}|}\alpha_k^2    \\
& + \frac{2L_{\ell}^2\alpha_k^2(1-\gamma_k^2)}{m^2}\sum_{j=1}^p\sum_{t=1}^m\|w^{k}_{j,t}-(G(x_j,\theta_t,\beta^{k-1}) - f^\circ(x_j,\theta_{t}))\|^2+\frac{2pL_{\ell}^2\alpha_k^2(1-\gamma_k^2)}{m}D_g^2   \\
& + \frac{p L_\ell^2\alpha_k^2\gamma_k}{m}    \left(\frac{2 U_G^2}{|\cC|} + 2 D_g^2\right)  + \left(\frac{p L_\ell^2V_G^2\alpha_k^2\gamma_k^{-1} }{m}+mp\gamma_k^{-1}(1+\gamma_k)V_G^2\right)\|\beta^k-\beta^{k-1}\|^2   \\
& + 2mp\gamma_k^3(1+\gamma_{k})L_\ell^2U_G^2/|\cC|.   
\end{array}
\end{equation}
Taking expectation on the both sides and using $1+\gamma_k\leq 2$, $(1-\gamma_k^2)\leq1$ and  $\Exp_k[\|\beta^{k+1}-\beta^k\|^2]\leq \frac{pL_{\ell}^2V_G^2}{m|\tilde{\cC}|}\alpha_k^2$, we have
\begin{equation}
\begin{array}{ll} \label{eq:Jeq2}
&\Exp[J^{k+1}]  \\
=&(1+\max(V_G^2,1)2m^{-1}p\alpha_k^2\gamma_k^{-1})\Exp[J^{k}]-2\alpha_k\Exp[\cL(\beta^k,\lambda^*)-\cL(\beta^*,\lambda^k)] +\frac{pL_{\ell}^2V_G^2}{m|\tilde{\cC}|}\alpha_k^2 \\
& + \frac{2L_{\ell}^2\alpha_k^2(1-\gamma_k^2)}{m^2}\sum_{j=1}^p\sum_{t=1}^m\Exp[\|w^{k}_{j,t}-(G(x_j,\theta_t,\beta^{k-1}) - f^\circ(x_j,\theta_{t}))\|^2] + \frac{2p L_{\ell}^2\alpha_k^2(1-\gamma_k^2)}{m}D_g^2      \\	
& + \left(\frac{p L_\ell^2V_G^2\alpha_k^2\gamma_k^{-1} }{m}+mp\gamma_k^{-1}(1+\gamma_k)V_G^2\right)\Exp[\|\beta^k-\beta^{k-1}\|^2]   \\		
& + \frac{p L_\ell^2\alpha_k^2\gamma_k}{m}    \left(\frac{2 U_G^2}{|\cC|} + 2 D_g^2\right)   +2mp\gamma_k^3(1+\gamma_{k})L_\ell^2U_G^2/|\cC|      	 \\	
\leq& (1+\max(V_G^2,1)2m^{-1}p\alpha_k^2\gamma_k^{-1})\Exp[J^{k}]-2\alpha_k\Exp[\cL(\beta^k,\lambda^*)-\cL(\beta^*,\lambda^k)] +\frac{pL_{\ell}^2V_G^2}{m|\tilde{\cC}|}\alpha_k^2 \\
& + \Bigg(\frac{2L_{\ell}^2\alpha_k^2(1-\gamma_k)}{m^2}\sum_{j=1}^p\sum_{t=1}^m\left\|w^{k}_{j,t}-(G(x_j,\theta_t,\beta^{k-1}) - f^\circ(x_j,\theta_{t}))\right\|^2 + \frac{2p^2L_{\ell}^4V_G^4}{m^2|\tilde{\cC}|}\alpha_k^4\gamma_k^{-1}  \\
& + \frac{4pL_{\ell}^2U_G^2\alpha_k^2\gamma_k^2}{m|\cC|}\Bigg)  + \frac{2pL_{\ell}^2\alpha_k^2}{m}D_g^2+\frac{p^2L_{\ell}^4V_G^4}{m^2|\tilde{\cC}|}\alpha_k^4\gamma_k^{-1} + \frac{2p^2L_{\ell}^2V_G^4}{|\tilde{\cC}|}\alpha_k^2\gamma_k^{-1}  \\
& + \frac{p L_\ell^2\alpha_k^2\gamma_k}{m}    \left(\frac{2 U_G^2}{|\cC|} + 2 D_g^2\right)   +4mp\gamma_k^3L_\ell^2U_G^2/|\cC|.
\end{array}
\end{equation}
Let $N>0$, by rearranging the terms in the preceding relation and taking its sum over $k-N,\dots,k$, we have
\allowdisplaybreaks
\begin{equation}
\begin{array}{ll}\label{eq:expcL}
& 2\sum_{t=k-N}^{k}\Exp[\cL(\beta^t,\lambda^*)-\cL(\beta^*,\lambda^t)]   \\
\leq& \sum_{t=k-N}^{k}\frac{1}{\alpha_t}\left((1+\max(V_G^2,1)2m^{-1}p\alpha_t^2\gamma_t^{-1})\Exp[J^{t}]-\Exp[J^{t+1}]\right)   \\
&+ \sum_{t=k-N}^{k}\Bigg(\frac{pL_{\ell}^2V_G^2}{m|\tilde{\cC}|}\alpha_t +\frac{2p^2L_{\ell}^4V_G^4}{m^2|\tilde{\cC}|}\alpha_t^3\gamma_t^{-1} + \frac{4pL_{\ell}^2U_G^2\alpha_t\gamma_t^2}{m|\cC|}  +   \frac{2pL_{\ell}^2\alpha_t}{m}D_g^2+ \frac{p^2L_{\ell}^4V_G^4}{m^2|\tilde{\cC}|}\alpha_t^3\gamma_k^{-1}  \\
&  +  \frac{2p^2L_{\ell}^2V_G^4}{|\tilde{\cC}|}\alpha_t\gamma_t^{-1}  + \frac{p L_\ell^2\alpha_t\gamma_t}{m}    \left(\frac{2 U_G^2}{|\cC|} + 2 D_g^2\right)   +4mp\alpha_t^{-1}\gamma_t^3L_\ell^2U_G^2/|\cC| \Bigg)  \\
&	+  \sum_{t=k-N}^{k}\frac{2pL_{\ell}^2\alpha_t^2(1-\gamma_t)}{m}D_w.
\end{array}
\end{equation}
For the first term in the right hand side of \eqref{eq:expcL}, we have 
\begin{equation}
\begin{array}{ll}\label{eq:expJ}
&\sum_{t=k-N}^{k}\frac{1}{\alpha_t}\left((1+\max(V_G^2,1)2m^{-1}p\alpha_t^2\gamma_t^{-1})\Exp[J^{t}]-\Exp[J^{t+1}]\right) \\
=&\sum_{t=k-N}^{k}\frac{1}{\alpha_t}\Exp[J^{t}]-\sum_{t'=k-N+1}^{k+1}\frac{1}{\alpha_{t^{'}-1}}\Exp[J^{t'}]-\sum_{t=k-N}^{k}\max(V_G^2,1)2m^{-1}p\alpha_t\gamma_t^{-1}\Exp[J^{t}]  \\
\leq& \sum_{t=k-N+1}^{k}\left(\frac{1}{\alpha_t}-\frac{1}{\alpha_{t-1}}\right)D+\frac{1}{\alpha_{k-N}}D-\max(V_G^2,1)2m^{-1}pD\sum_{t=k-N}^{k}\alpha_t\gamma_t^{-1} \\				
\leq& \frac{1}{\alpha_k}D-\max(V_G^2,1)2m^{-1}pD\sum_{t=k-N}^{k}\alpha_t\gamma_t^{-1},
\end{array}
\end{equation}		
and then plug (\ref{eq:expJ}) into (\ref{eq:expcL}) yielding
\begin{equation*}
\begin{array}{ll}
& 2\sum_{t=k-N}^{k}\Exp[\cL(\beta^t,\lambda^*)-\cL(\beta^*,\lambda^t)] \\
\leq& \frac{1}{\alpha_k}D-\max(V_G^2,1)2m^{-1}pD\sum_{t=k-N}^{k}\alpha_t\gamma_t^{-1}   \\
&+ \frac{pL_{\ell}^2V_G^2}{m|\tilde{\cC}|}\sum_{t=k-N}^{k}\alpha_t +\frac{2p^2L_{\ell}^4V_G^4}{m^2|\tilde{\cC}|}\sum_{t=k-N}^{k}\alpha_t^3\gamma_t^{-1} + \frac{4pL_{\ell}^2U_G^2}{m|\cC|}\sum_{t=k-N}^{k}\alpha_t\gamma_t^2  \\
& +    \frac{2pL_{\ell}^2}{m}D_g^2\sum_{t=k-N}^{k}\alpha_t  + \frac{p^2L_{\ell}^4V_G^4}{m^2|\tilde{\cC}|}\sum_{t=k-N}^{k}\alpha_t^3\gamma_k^{-1}  +  \frac{2p^2L_{\ell}^2V_G^4}{|\tilde{\cC}|}\sum_{t=k-N}^{k}\alpha_t\gamma_t^{-1}  \\
& + \frac{p L_\ell^2}{m} \left(\frac{2 U_G^2}{|\cC|}+ 2 D_g^2\right)\sum_{t=k-N}^{k}\alpha_t\gamma_t    + \frac{4mpL_\ell^2U_G^2}{|\cC|}\sum_{t=k-N}^{k}\alpha_t^{-1}\gamma_t^3  +  \frac{2pL_{\ell}^2D_w}{m} \sum_{t=k-N}^{k} \alpha_t^2(1-\gamma_t).
\end{array}
\end{equation*}
Let the step sizes be $\alpha_k=k^{-a}$ and $\gamma_k=k^{-b}$, where $a,b$ are scalars in $(0,1)$. We derive
\begin{equation*}
\begin{array}{ll}
& 2\sum_{t=k-N}^{k}\Exp[\cL(\beta^t,\lambda^*)-\cL(\beta^*,\lambda^t)] \\
\leq & \Bigg(k^aD + (\max(V_G^2,1)2m^{-1}pD +\frac{2p^2L_{\ell}^2V_G^4}{|\tilde{\cC}|})(k^{b-a+1}-(k-N)^{b-a+1})(\log k)^{1_{a=b+1}} \\
& + \left(\frac{pL_{\ell}^2V_G^2}{m|\tilde{\cC}|}+\frac{2pL_{\ell}^2D_g^2}{m}\right)(k^{1-a}-(k-N)^{1-a})(\log k)^{1_{a=1}}   \\
& + \left(\frac{p^2L_{\ell}^4V_G^4}{m^2|\tilde{\cC}|} + \frac{2p^2L_{\ell}^4V_G^4}{m^2|\tilde{\cC}|}\right)(k^{1-3a+b}-(k-N)^{1-3a+b})(\log k)^{1_{b=3a-1}}   \\   
& + \frac{4pL_{\ell}^2U_G^2}{m|\cC|}(k^{1-a-2b}-(k-N)^{1-a-2b})(\log k)^{1_{a=1-2b}}   \\
& + \frac{p L_\ell^2}{m} \left(\frac{2 U_G^2}{|\cC|}+ 2 D_g^2\right) (k^{1-a-b}-(k-N)^{1-a-b})(\log k)^{1_{a=1-b}}   
\\ 
& + \frac{4mpL_\ell^2U_G^2}{|\cC|}(k^{a-3b+1}-(k-N)^{a-3b+1})(\log k)^{1_{a=3b-1}} 
\notag\\ 
&+ 
\frac{2pL_{\ell}^2D_w}{m} (k^{1-2a}-(k-N)^{1-2a})(\log k)^{1_{1=2a}}\Bigg),
\end{array}  
\end{equation*} 
where $1_A = 1$ if $A$ is true and $1_A = 0$ if $A$ is false. It is important to note that the $\log k$ term arises from the sum $\sum_{t=1}^{k}\frac{1}{t}$, which is asymptotically approximated by $\ln k+\gamma$, where $\gamma$ is the Euler constant. 
Taking $N=N_k=k/2$, we obtain
\begin{equation*}
\begin{array}{ll}
&\Exp[\cL(\tilde{\beta}^k,\lambda^*)-\cL(\beta^*,\tilde{\lambda}^k)]  \\
\leq& \frac{1}{N_k}\sum_{t=k-N}^{k}\Exp[\cL(\beta^t,\lambda^*)-\cL(\beta^*,\lambda^t)] \\
\leq& \Bigg(k^{a-1}D + (\max(V_G^2,1)2m^{-1}pD +\frac{2p^2L_{\ell}^2V_G^4}{|\tilde{\cC}|})k^{b-a}(\log k)^{1_{a=b+1}} \\
& + \left(\frac{pL_{\ell}^2V_G^2}{m|\tilde{\cC}|}+\frac{2pL_{\ell}^2D_g^2}{m}\right)k^{-a}(\log k)^{1_{a=1}}  + \left(\frac{p^2L_{\ell}^4V_G^4}{m^2|\tilde{\cC}|} + \frac{2p^2L_{\ell}^4V_G^4}{m^2|\tilde{\cC}|}\right)k^{-3a+b}(\log k)^{1_{b=3a-1}}   \\   
& + \frac{4pL_{\ell}^2U_G^2}{m|\cC|}k^{-a-2b}(\log k)^{1_{a=1-2b}}  + \frac{p L_\ell^2}{m} \left(\frac{2 U_G^2}{|\cC|}+ 2 D_g^2\right) k^{-a-b}(\log k)^{1_{a=1-b}} \\
&  + \frac{4mpL_\ell^2U_G^2}{|\cC|}k^{a-3b}(\log k)^{1_{a=3b-1}} + \frac{2pL_{\ell}^2D_w}{m} k^{-2a}(\log k)^{1_{1=2a}}\Bigg)   \\
=& \mathcal{O}(k^{-\frac{1}{3}}).
\end{array}
\end{equation*}
The optimal bound is achieved when $a=\frac{2}{3}$, and $b = \frac{1}{3}$, thus concluding the proof.

\end{document}